\documentclass[hidelinks,onefignum,onetabnum]{siamart251216}
\usepackage[utf8]{inputenc}
\usepackage{amsfonts}
\usepackage{graphicx}
\usepackage{amssymb}
\usepackage{bbm}
\usepackage{mathtools}
\usepackage{latexsym}
\usepackage{listings}
\usepackage{multirow}
\usepackage{enumitem}
\usepackage{siunitx}
\usepackage{algpseudocode}
\usepackage{tcolorbox}
\usepackage{placeins}

\newsiamthm{lem}{Lemma}

\newsiamthm{prop}{Proposition}
\newsiamthm{assump}{Assumption}
\newsiamthm{coro}{Corollary}

\newcommand{\RR}{\mathbb{R}}

\newcommand{\pt}{\partial_t}

\newcommand{\nx}{\nabla_x}

\newcommand{\parentheses}[1]{\left(#1\right)}

\newcommand{\rom}[1]{\uppercase\expandafter{\romannumeral #1\relax}}

\DeclareMathOperator*{\argmin}{arg\,min}

\title{Parametric Score-based Normalizing Flows for Fokker--Planck Equations
\thanks{\textbf{Funding:} The work of Mo Zhou was supported
in part by NSFC no.~12288101 and the startup grant from
Peking University.}
}

\author{Mo Zhou\thanks{School of Mathematical Sciences, Peking University, Beijing, China 
  (\email{zhoumo@math.pku.edu.cn}, \url{https://mozhou1995.github.io/}).}
\and Wuchen Li\thanks{Department of Mathematics, University of South Carolina, Columbia, SC 
  (\email{wuchen@mailbox.sc.edu}, \url{https://people.math.sc.edu/wuchen/}).}}

\headers{Parametric Score-based Normalizing Flows}{M. Zhou, W. Li}

\begin{document}

\maketitle

\begin{abstract}
We propose parametric score-based normalizing flows (ParaSNF),
a deterministic particle method for solving Fokker--Planck
equations. By projecting the score evolution equation onto the
tangent space of a parametric score family, ParaSNF avoids
repeated nonlinear optimization and requires only a linear
least-squares solve at each stage. We also introduce feedback and
damping mechanisms to mitigate error accumulation and establish
consistency and stability of the ParaSNF
dynamics. Numerical experiments demonstrate the accuracy and
scalability of ParaSNF and the effectiveness of the stabilization
mechanisms.
\end{abstract}



\section{Introduction}

The Fokker--Planck equation governs the evolution of probability
densities in stochastic dynamical systems and plays a central role
in statistical physics, sampling, and stochastic control
\cite{jordan1998variational}.
In high dimensions, grid-based methods suffer from the curse of
dimensionality. While stochastic particle simulations provide a
convenient way to estimate expectations, recovering the density
and its logarithmic gradient from samples remains challenging.

Deterministic particle methods reformulate the Fokker--Planck
equation as a continuity equation with a velocity field depending
on the score function, defined as the
gradient of the log-density~\cite{carrillo2019blob}.
The resulting probability flow preserves the time marginals of
the stochastic dynamics and is closely related to continuous
normalizing flows~\cite{chen2018neural} and score-based generative
models~\cite{song2021score}.
Along particle trajectories, both the log-density and the score
satisfy ordinary differential equations (ODEs)
\cite{shen2022self,boffi2023probability,zhou2025score}.
The main challenge is that the velocity depends on the unknown
score of the evolving density.

To address this challenge, one can estimate the score from
the current particle distribution via score matching
\cite{hyvarinen2005estimation} and then evolve the particles
\cite{maoutsa2020interacting}.
For nonlinear score parametrizations, this typically requires repeated
nonlinear optimization throughout the evolution.
Alternatively, one can parametrize the velocity field and use
the score transport equation to assess the self-consistency
of the induced probability flow~\cite{shen2022self}.
In particular, the mean field control formulation minimizes the velocity mismatch
over a time interval~\cite{zhou2026simulating}, which requires repeated flow simulations
and gradient computations through the particle dynamics.

To avoid repeated score estimation and global-in-time optimization,
we transfer the score transport equation to the parameter space.
Given the current score and the induced velocity field,
the material derivative of the score along each particle trajectory
can be evaluated explicitly using spatial derivatives of the
velocity field. This suggests the possibility of evolving a
parametric score representation simultaneously with the particles.
This naturally gives rise to the question:
\emph{Can we directly evolve the parameters of a score model
while maintaining consistency between the parametrized score
and the density generated by the induced probability flow?}

To address this question, we propose \emph{parametric score-based
normalizing flows} (ParaSNF), a dynamical approximation method
for solving Fokker--Planck equations. We parametrize the score
function and determine the probability-flow velocity from the
drift, the diffusion matrix, and the parametrized score.
Each particle carries a score governed by the associated score
transport equation. With exact initialization,
the carried score coincides with the score of the generated density.
Thus, maintaining agreement between the parametrized and carried
scores ensures that the generated density satisfies the original
Fokker--Planck equation.

ParaSNF determines the parameter dynamics by matching the material
derivatives of the parametrized and carried scores through
tangent-space projection. This follows the Dirac--Frenkel
variational principle~\cite{dirac1930note,frenkel1934wave,lubich2008quantum}
which has been used in dynamical low-rank approximation~\cite{koch2007dynamical}
and Neural Galerkin methods~\cite{bruna2024neural}.
The resulting least-squares problem is linear in the parameter
velocity even for nonlinear parametrizations, allowing the particles,
carried scores, and parameters to evolve simultaneously without
repeated nonlinear score fitting or global-in-time optimization.

To the best of our knowledge, this is the first work to solve
Fokker--Planck equations by directly evolving score parameters
through material-derivative matching.
Our \textbf{main contributions} are as follows:
\begin{enumerate}
\item We derive ParaSNF, a dynamical approximation method for Fokker--Planck
equations based on a particle approximation of the tangent-space
projection. The method accommodates nonlinear score families and
avoids repeated nonlinear fitting during the evolution.

\item We develop two stabilization mechanisms to mitigate error
accumulation. Feedback corrects discrepancies between the parametrized and carried
scores by exponentially discounting the projection residuals.
Damping acts on the carried scores
to reduce the accumulation of errors in the score transport equation.

\item We establish consistency and finite-time stability of
the ParaSNF dynamics, quantifying how initialization,
tangent approximation, and regression errors affect the score,
velocity, and relative entropy. The analysis accommodates
singular diffusion matrices.

\item We investigate the accuracy, temporal convergence, and
computational scalability of ParaSNF, as well as the effectiveness
of the feedback and damping mechanisms, through three numerical
examples: a high-dimensional interacting Ornstein--Uhlenbeck
process, underdamped Langevin dynamics in a double-well potential,
and an evolving double-wing spiral distribution.
\end{enumerate}

\paragraph{Related work}
Deterministic particle methods for diffusion include energy-based
discretizations and regularizations
\cite{carrillo2016convergence,carrillo2017numerical,carrillo2019blob},
kinetic JKO schemes~\cite{lee2026kinetic}, and score-based
transport methods~\cite{boffi2023probability}.
The latter estimate scores from samples using score matching
and its variants
\cite{hyvarinen2005estimation,vincent2011connection,song2020sliced}.
Extensions include mean-field Fokker--Planck
equations~\cite{lu2024meanfield}, the homogeneous Landau
equation~\cite{huang2025landau,ilin2025transport}, and
jump-diffusion processes through nonlocal L\'evy
scores~\cite{huang2026levy,liu2026denoising}.
Related inverse problems arise in learning stochastic cell dynamics
from population snapshots through unbalanced optimal transport
and Schr\"odinger bridges
\cite{zhang2025learning,zhang2025modeling}.

The score evolution equation has been exploited in diffusion
models~\cite{lai2023fp} and physics-informed neural
networks~\cite{hu2025score}.
Other approaches enforce probability-flow self-consistency
\cite{shen2022self,boffi2023probability} or minimize the continuity
equation residual~\cite{wu2025adaptive}.
In stochastic mean field control, scores can be evaluated through
invertible transport maps~\cite{zhao2025variational,gao2026self}
or evolved along characteristics
\cite{zhou2025forward,zhou2025score,zhou2026simulating}.
Score transport has also been extended to aggregation--diffusion
and reaction--diffusion equations
\cite{li2026aggregation,hou2026reaction}.
While~\cite{zhou2026simulating} uses transported scores to evaluate
a velocity-matching objective over time, ParaSNF uses their material
derivatives to determine the instantaneous parameter update.

Parametric approaches to Fokker--Planck equations include
exponential-family projections~\cite{brigo2009projecting},
variational neural density approximations~\cite{reh2022variational},
and Wasserstein gradient flows~\cite{jordan1998variational}
restricted to parametrized transport maps
\cite{liu2022neural,jin2025parameterized}.
Conditional normalizing flows have also been used to learn
transition densities~\cite{zeng2026transition}.
ParaSNF directly parametrizes the score without requiring
an explicit density representation.

The tangent-space projection in ParaSNF follows the Dirac--Frenkel
principle underlying dynamical low-rank approximation
\cite{koch2007dynamical} and Neural Galerkin methods
\cite{bruna2024neural,berman2023randomized}.
Recent developments include adaptive sampling through coupled
particle and parameter dynamics~\cite{wen2024coupling} and
Neural Galerkin approximations of transition densities using
normalizing flows~\cite{saporiti2026neural}.
In ParaSNF, the score-induced particle distribution determines
the projection inner product, while the carried scores provide
feedback for the parameter dynamics.

\paragraph{Organization}
Section~\ref{sec:parasnf} derives the parameter dynamics and
examines free-energy dissipation.
Section~\ref{sec:algorithm} presents the particle implementation,
damping mechanism, and time discretization.
Section~\ref{sec:analysis} establishes consistency and finite-time
stability.
Section~\ref{sec:numerics} reports the numerical results.
Finally, Section~\ref{sec:conclusion} concludes the paper and
discusses future research directions.
Appendices~\ref{supp:sec:ou}--\ref{supp:sec:spiral}
provide implementation details and additional numerical
results for the three examples.

\section{Parametric score-based normalizing flows}\label{sec:parasnf}

Consider the $n$-dimensional stochastic differential equation
\begin{equation}\label{eq:SDE}
dX_t
=
b(t,X_t)\,dt+\sqrt{2}\,\sigma\,dW_t,
\qquad X_0\sim\rho_0,
\end{equation}
where $b:[0,T]\times\RR^n\to\RR^n$ is the drift function,
$\sigma\in\RR^{n\times m}$ is a constant diffusion
coefficient, and $W_t$ is an $m$-dimensional standard
Brownian motion. $\rho_0$ is a smooth initial density. Denote $D:=\sigma\sigma^\top\in\RR^{n\times n}$.

\subsection{Probability flow and score dynamics}
Let $\rho_t^*$ denote the probability density of $X_t$.
It satisfies the Fokker--Planck equation
\begin{equation}\label{eq:FP}
\pt\rho_t^*(x)
+
\nx\cdot
\parentheses{b(t,x)\rho_t^*(x)}
=
\nx\cdot(D\nx\rho_t^*(x)),
\qquad
\rho_0^*=\rho_0.
\end{equation}
We define the score function by $s_t^*(x):=\nx\log\rho_t^*(x)$.
Using the identity $D\nx\rho_t^* =\rho_t^*Ds_t^*$,
the Fokker--Planck equation \eqref{eq:FP} can be rewritten
as a continuity equation
\begin{equation}\label{eq:continuity}
\pt\rho_t^*+ \nx\cdot(\rho_t^*f_t^*) = 0,
\end{equation}
where $f_t^*(x) = b(t,x)-Ds_t^*(x)$ is the probability-flow velocity associated with the Fokker--Planck equation.

Let $S_\theta:\mathbb R^n\to\mathbb R^n$ be a
parametric score family with $\theta\in\mathbb R^{d_\theta}$. Define the induced velocity by
\begin{equation}\label{eq:score_parametrization}
f(t,\theta;x):=b(t,x)-DS_\theta(x),\qquad
f_t(x):=f(t,\theta_t;x).
\end{equation}
The parameters $\theta_t$ evolve continuously in time. The flow
$\dot x_t=f_t(x_t)$, $x_0\sim\rho_0$, generates the density $\rho_t$ satisfying
\begin{equation}\label{eq:learned_continuity}
\partial_t\rho_t +\nabla_x\cdot\bigl((b-DS_{\theta_t})\rho_t\bigr)=\partial_t\rho_t+\nabla_x\cdot(\rho_t f_t)=0.
\end{equation}
Along the particle trajectory, the geometric score $s_t^{\rm geo}=\nabla \log\rho_t(x_t)$ satisfies
\begin{equation}\label{eq:parametric_score_ode}
    \dot s_t^{\rm geo}
    =\mathcal C_t(x_t,s_t^{\rm geo}),
    \qquad
    s_0^{\rm geo}=\nabla_x\log\rho_0(x_0),
\end{equation}
where $\mathcal C_t(x,s):=-\nabla_x f_t(x)^\top s
-\nabla_x(\nabla_x\cdot f_t)(x)$ is the score transport operator~\cite{zhou2025score}. The log-density variable $l_t := \log\rho_t(x_t)$ satisfies
\begin{equation}\label{eq:log_density_dynamic}
\dot l_t=-\nabla_x\cdot f_t(x_t),\qquad l_0=\log\rho_0(x_0).
\end{equation}
Consequently, the geometric score and the log-density generated by
the parametrized probability flow can be evolved
simultaneously with the particle trajectories,
without explicitly reconstructing the density.

\subsection{Parameter dynamics via tangent-space projection}
The density $\rho_t$ generated by the parametric probability flow satisfies
\[
    \partial_t\rho_t+\nabla_x\cdot(b\rho_t)
    =\nabla_x\cdot(D\nabla_x\rho_t)
    +\nabla_x\cdot\left(
        \rho_t D(S_{\theta_t}-\nabla_x\log\rho_t)
    \right).
\]
The last term characterizes the perturbation of the
Fokker--Planck equation~\eqref{eq:FP} induced by the parametrized score
approximation. In particular, if the self-consistency condition
\begin{equation}\label{eq:score_self_consistency}
    S_{\theta_t}(x_t)
    =\nabla_x\log\rho_t(x_t)
    =s_t^{\rm geo}
\end{equation}
holds throughout the evolution, then $\rho_t=\rho_t^*$. This observation motivates us to
evolve the parameters $\theta_t$ so as to maintain
\eqref{eq:score_self_consistency}.

To avoid repeatedly estimating the geometric score from
particles, we introduce the carried score $s_t$, which
evolves along each trajectory according to
\begin{equation}\label{eq:carried_score_ode}
    \dot s_t=\mathcal C_t(x_t,s_t).
\end{equation}
With exact initialization $s_0=\nabla_x\log\rho_0(x_0)$,
uniqueness of \eqref{eq:parametric_score_ode} yields
$s_t=s_t^{\rm geo}$. Thus, \eqref{eq:score_self_consistency} reduces to $S_{\theta_t}(x_t)=s_t$. Therefore, we define the score matching discrepancy along the particle trajectory by 
\[\delta_t:=S_{\theta_t}(x_t)-s_t.\]

The key idea of ParaSNF is to maintain this score consistency
dynamically by matching the material derivatives of the
parametric and carried scores. If $\frac{\mathrm d}{\mathrm dt}S_{\theta_t}(x_t)=\frac{\mathrm d}{\mathrm dt}s_t$ and $\delta_0=0$,
then the condition $\delta_t=0$ is preserved. Taking the total derivative of $\delta_t$ yields
\begin{equation}
    \dot\delta_t
    =\nabla_\theta S_{\theta_t}(x_t)\dot\theta_t+r_t,
    \label{eq:score_discrepancy_dynamics}
\end{equation}
where $r_t:=\nabla_x S_{\theta_t}(x_t)f_t(x_t)-\mathcal C_t(x_t,s_t)$.
This residual $r_t$ describes the instantaneous change in
the score matching discrepancy due to the particle and
carried score dynamics with fixed parameters. Therefore, a natural choice is to determine $\dot\theta_t$
by minimizing $\mathbb E_{\rho_t}[|\dot\delta_t|^2]$.

However, matching the material derivatives alone does not
correct existing discrepancies. To reduce the accumulation
of errors, we introduce a feedback term and propose the
following parameter dynamics:
\begin{equation}
    \dot\theta_t\in
    \arg\min_{\xi\in\mathbb R^{d_\theta}}
    \mathbb E_{\rho_t}
    \left[
        \left|
            \nabla_\theta S_{\theta_t}(x_t)\xi
            +r_t+\kappa\delta_t
        \right|^2
    \right],
    \label{eq:parasnf_parameter_update}
\end{equation}
where $\kappa\geq0$ is a feedback coefficient
that controls the accumulated discrepancy.
If the minimum in \eqref{eq:parasnf_parameter_update} 
is zero along the evolution, then
$\delta_t=e^{-\kappa t}\delta_0$.
Unlike implicit score matching, which generally involves
nonlinear optimization over the parameters, ParaSNF requires only a linear least-squares problem
for the parameter velocity, even when $S_\theta$ depends
nonlinearly on $\theta$.

Define the tangent Jacobian and the feedback-adjusted
residual by
\[
    A_t(x):=\nabla_\theta S_{\theta_t}(x),
    \qquad
    h_t:=r_t+\kappa\delta_t.
\]
Then, we define the Gram matrix $G_t$ and the vector $g_t$ by
\[
    G_t:=\mathbb E_{\rho_t}
    [A_t(x_t)^\top A_t(x_t)],
    \qquad
    g_t:=\mathbb E_{\rho_t}
    [A_t(x_t)^\top h_t].
\]
The parameter dynamics satisfy the normal equations
$G_t\dot\theta_t=-g_t$, whose minimum-norm solution gives
the parametric score-based normalizing flow (ParaSNF)
\begin{equation}
    \dot\theta_t=-G_t^\dagger g_t,
    \label{eq:parasnf_parameter_dynamics}
\end{equation}
where $G_t^\dagger$ denotes the Moore--Penrose pseudoinverse of $G_t$.

Let $\Pi_t$ denote the orthogonal projection onto the tangent space
\[
    \mathcal T_t=\mathcal T_{\theta_t}:=
    \left\{A_t(\cdot)\xi:\xi\in\mathbb R^{d_\theta}\right\}
    \subset L^2(\rho_t;\mathbb R^n),
\]
where we identify trajectory-dependent quantities with
spatial functions through the inverse flow map.
Define the tangent residual by $p_t:=A_t\dot\theta_t+h_t$.
Then \eqref{eq:score_discrepancy_dynamics} becomes
\begin{equation}\label{eq:tangent_residual_dynamics}
    \dot\delta_t=-\kappa\delta_t+p_t(x_t).
\end{equation}
For an exact minimizer of \eqref{eq:parasnf_parameter_update},
the optimality condition yields
\[
    A_t\dot\theta_t=-\Pi_t h_t,
    \qquad
    p_t=(I-\Pi_t)h_t.
\]
Thus, the component of $h_t$ orthogonal to $\mathcal T_t$
determines the deviation from the desired discrepancy
dynamics $\dot\delta_t=-\kappa\delta_t$.

\subsection{Free-energy dissipation}
\label{sec:energy_dissipation}

In this subsection, we consider the case where the drift
$b$ is time-independent and the Fokker--Planck equation
admits a unique stationary density $\pi$ satisfying
$\nabla_x\cdot(\pi b)=\nabla_x\cdot(D\nabla_x\pi)$.
Define the relative free energy and the relative score by
\begin{equation}\label{eq:free_energy}
    \mathcal E(\rho_t)
    :=D_{\mathrm{KL}}(\rho_t\|\pi),
    \qquad
    q_t^\pi(x)
    :=\nabla_x\log\frac{\rho_t(x)}{\pi(x)}.
\end{equation}
By~\eqref{eq:learned_continuity} and integration by parts,
\begin{equation}\label{eq:free_energy_dissipation}
    \frac{d}{dt}\mathcal E(\rho_t)
    =\int \partial_t\rho_t
    \log\frac{\rho_t}{\pi}\,dx
    =-\int \nabla_x\cdot(\rho_t f_t)
    \log\frac{\rho_t}{\pi}\,dx
    =\mathbb E_{\rho_t}
    \left[f_t^\top q_t^\pi\right].
\end{equation}
Let $\gamma:=D\nabla_x\log\pi-b$.
Since $\nabla_x\cdot(\pi\gamma)=0$, we have
\[
    \mathbb E_{\rho_t}[\gamma^\top q_t^\pi]
    =\int \pi\gamma^\top
    \nabla_x\left(\frac{\rho_t}{\pi}\right)\,dx=0.
\]

Define the geometric velocity-matching error by
\begin{equation}\label{eq:geometric_velocity_error}
    e_t:=f_t-b+D\nabla_x\log\rho_t
    =-D\bigl(S_{\theta_t}-\nabla_x\log\rho_t\bigr).
\end{equation}
Introducing the carried score error 
\[\zeta_t:=s_t-s_t^{\rm geo},\]
we obtain the decomposition $e_t(x_t)=-D(\delta_t+\zeta_t)$.
Writing $\|u\|_t^2:=\mathbb E_{\rho_t}[|u|^2]$
and substituting $f_t=-Dq_t^\pi-\gamma+e_t$ into~\eqref{eq:free_energy_dissipation} yields
\begin{equation}\label{eq:energy_error_identity}
    \begin{aligned}
    \frac{d}{dt}\mathcal E(\rho_t)
    &=-\|D^{1/2}q_t^\pi\|_t^2
    +\mathbb E_{\rho_t}[e_t^\top q_t^\pi]\\
    &=-\|D^{1/2}q_t^\pi\|_t^2
    -\mathbb E_{\rho_t}
    \left[(\delta_t+\zeta_t)^\top Dq_t^\pi\right].
    \end{aligned}
\end{equation}
The first term represents the physical free-energy
dissipation, while the second quantifies the perturbation
induced by score approximation.

Under exact initialization and the score transport~\eqref{eq:carried_score_ode}, we have
$\zeta_t=0$ and the perturbation depends only on $\delta_t$.
In general, the errors in the carried score $s_t$ may affect dissipation
even when $\delta_t=0$, motivating the stabilization
mechanism in Section~\ref{subsec:numerical_stabilization}.

\section{Numerical algorithm}
\label{sec:algorithm}

In this section, we present the numerical implementation
of ParaSNF. We first approximate the tangent-space
projection through an empirical linear least-squares problem. We then introduce an optional damping mechanism to
mitigate the accumulation of errors in the carried score
dynamics. Finally, we describe the time discretization
of the resulting coupled system.

\subsection{Particle approximation of the tangent-space projection}
\label{subsec:numerical_projection}

We draw $N_x$ particles $x_0^{(j)}\sim\rho_0$ for initialization.
If the initial score is known, we set
$s_0^{(j)}=\nabla_x\log\rho_0(x_0^{(j)})$ and choose $\theta_0$
to represent this score exactly if the score family permits.
If an exact representation is unavailable, we minimize the empirical loss
\[
\frac{1}{N_x}\sum_{j=1}^{N_x} \big|S_\theta(x_0^{(j)})-s_0^{(j)}\big|^2.
\]
If only samples from $\rho_0$ are available, we estimate $\theta_0$
by implicit score matching~\cite{hyvarinen2005estimation} on a fitting sample
$\{\tilde x_0^{(j)}\}_{j=1}^{N_{\rm fit}}$ drawn from $\rho_0$.
\begin{equation}\label{eq:numerical_initial_score_matching}
    \theta_0\in\argmin_\theta
    \frac{1}{N_{\rm fit}}\sum_{j=1}^{N_{\rm fit}}
    \left[
        \frac12\big|S_\theta(\tilde x_0^{(j)})\big|^2
        +\nabla_x\cdot S_\theta(\tilde x_0^{(j)})
    \right].
\end{equation}
We then set $s_0^{(j)}=S_{\theta_0}(x_0^{(j)})$ for each of the
$N_x$ particles, which gives $\delta_0^{(j)}=0$ even if the
fitted score $S_{\theta_0}$ differs from $\nabla_x\log\rho_0$.
When log densities are required and the normalized initial density
is available, we also set $l_0^{(j)}=\log\rho_0(x_0^{(j)})$.

\smallskip
Let $A_t^{(j)}=A_t(x_t^{(j)})$ and let $h_t^{(j)}$ denote
$h_t=r_t+\kappa\delta_t$ evaluated at $(x_t^{(j)},s_t^{(j)})$.
Replacing the expectation in \eqref{eq:parasnf_parameter_update}
by the empirical average gives
\begin{equation}\label{eq:numerical_tangent_feedback}
    \dot\theta_t\in\argmin_{\xi\in\mathbb R^{d_\theta}}
    \frac{1}{N_x}\sum_{j=1}^{N_x}
    \big|A_t^{(j)}\xi+h_t^{(j)}\big|^2.
\end{equation}
Define the stacked matrix and vector
\[
    \mathsf A_t=\frac{1}{\sqrt{N_x}}
    \begin{pmatrix} A_t^{(1)}\\ \vdots\\ A_t^{(N_x)} \end{pmatrix}
    \in\mathbb R^{nN_x\times d_\theta},
    \qquad
    \mathsf h_t=\frac{1}{\sqrt{N_x}}
    \begin{pmatrix} h_t^{(1)}\\ \vdots\\ h_t^{(N_x)} \end{pmatrix}
    \in\mathbb R^{nN_x}.
\]
The minimum-norm solution is $\dot\theta_t=-\mathsf A_t^\dagger\mathsf h_t$.
If $\mathsf A_t$ is ill-conditioned, we regularize the
update using truncated SVD or ridge regression, as
specified in the numerical examples.

\smallskip
Once $\mathsf A_t$ and $\mathsf h_t$ are given, the parameter update only requires solving a linear least-squares problem, even for a nonlinear score parametrization. For $nN_x\ge d_\theta$, a dense QR factorization
costs $\mathcal O(N_x n d_\theta^2)$ operations and storing the matrix
requires $\mathcal O(N_x n d_\theta)$ memory. Both costs scale linearly
with $N_x$.

\subsection{Stabilization of the carried score dynamics}
\label{subsec:numerical_stabilization}

For a prescribed parameter path $\theta_t$, subtracting
\eqref{eq:parametric_score_ode} from
\eqref{eq:carried_score_ode} yields
\[
    \dot\zeta_t=-\nabla_x f_t(x_t)^\top\zeta_t.
\]
Therefore, the error of initial score estimation or
numerical integration may accumulate during transport.
To mitigate this effect, we introduce a damping term
that drives the carried score toward the parametric score,
\begin{equation}\label{eq:numerical_score_damping}
    \dot s_t
    =\mathcal C_t(x_t,s_t)
    +\eta_d\bigl(S_{\theta_t}(x_t)-s_t\bigr)
    =\mathcal C_t(x_t,s_t)+\eta_d\delta_t,
\end{equation}
where $\eta_d\geq0$ is a damping coefficient. We retain the form of the parameter update
\eqref{eq:numerical_tangent_feedback}, with the carried
score $s_t$ now evolved according to
\eqref{eq:numerical_score_damping}.
The resulting carried score error satisfies
\begin{equation}
    \dot\zeta_t
    =-\bigl(\nabla_x f_t(x_t)^\top+\eta_d I_n\bigr)\zeta_t
    +\eta_d\bigl(S_{\theta_t}(x_t)-s_t^{\rm geo}\bigr).
\end{equation}
The term $-\eta_d\zeta_t$ reduces the propagation
of existing errors, while the last term introduces
an additional error due to score parametrization.

\subsection{Time discretization}
\label{subsec:numerical_time}

Combining the empirical tangent projection with the
particle and carried score dynamics, we obtain the
following coupled system of ordinary differential
equations:
\begin{equation}\label{eq:numerical_particle_dynamics}
    \begin{aligned}
    \dot x_t^{(j)}
    &=f_t(x_t^{(j)}),\\
    \dot s_t^{(j)}
    &=\mathcal C_t(x_t^{(j)},s_t^{(j)})
    +\eta_d\delta_t^{(j)},\\
    \dot\theta_t
    &=-\mathsf A_t^\dagger\mathsf h_t,
    \end{aligned}
    \qquad j=1,\ldots,N_x.
\end{equation}
Collecting all the unknowns into
\[
    Y_t=\bigl(\theta_t,
    \{x_t^{(j)},s_t^{(j)}\}_{j=1}^{N_x}\bigr),
\]
we write the coupled system in the compact form
\[
    \dot Y_t=F(t,Y_t).
\]
When the log-density $l_t$ is needed, we augment $Y_t$
with $l_t^{(j)}$ satisfying
$\dot l_t^{(j)}=-\nabla_x\cdot f_t(x_t^{(j)})$.

Let $Y_i$ approximate $Y_{t_i}$ at $t_i=i\Delta t$.
The forward Euler scheme evaluates all components at the same state,
\begin{equation}\label{eq:numerical_euler}
    Y_{i+1}=Y_i+\Delta t\,F(t_i,Y_i).
\end{equation}
The explicit midpoint scheme (RK2) takes the form
\begin{equation}\label{eq:numerical_RK2}
    \begin{aligned}
        K_1 &= F(t_i,Y_i),\\
        K_2 &= F\bigl(t_i+\tfrac12\Delta t,
                     Y_i+\tfrac12\Delta t\,K_1\bigr),\\
        Y_{i+1} &= Y_i+\Delta t\,K_2.
    \end{aligned}
\end{equation}
At the midpoint, we recompute both $\mathsf A_t$ and $\mathsf h_t$
using the intermediate parameters, particles, and carried scores.
Thus RK2 requires two tangent projections per step and Euler requires one. The algorithm is summarized in Algorithm~\ref{alg:parasnf}.
\begin{algorithm}[htbp]
\caption{Parametric score-based normalizing flow (ParaSNF)}
\label{alg:parasnf}
\begin{algorithmic}[1]
\Require Drift $b$, diffusion matrix $D$, initial distribution
$\rho_0$, score family $S_\theta$, particle number $N_x$,
step size $\Delta t$, terminal time $T$, coefficients
$\kappa,\eta_d\geq 0$.
\Ensure Particle trajectories, carried scores,
score parameters, and optionally log densities.

\State Initialize $\theta_0$, $\{x_0^{(j)},s_0^{(j)}\}_{j=1}^{N_x}$, and optionally $\{l_0^{(j)}\}_{j=1}^{N_x}$
as in Section~\ref{subsec:numerical_projection}.

\For{$i=0,\ldots,T/\Delta t-1$}
    \For{each stage of the time integration scheme}
        \State Evaluate $f_t$, $\mathcal C_t$, $A_t^{(j)}$,
        and $h_t^{(j)}$ at the current stage.
        \State Compute $\dot\theta_t$ by solving
        \eqref{eq:numerical_tangent_feedback},
        with regularization if necessary.
        \State Compute $\dot x_t^{(j)}$ and $\dot s_t^{(j)}$
        using \eqref{eq:numerical_particle_dynamics}.
        \State Optionally compute $\dot l_t^{(j)}$
        using \eqref{eq:log_density_dynamic}.
    \EndFor
    \State Update the coupled state according to \eqref{eq:numerical_euler} or \eqref{eq:numerical_RK2}.
\EndFor

\State \Return $\{x_t^{(j)},s_t^{(j)}\}_{j=1}^{N_x}$,
$\theta_t$, and optionally $\{l_t^{(j)}\}_{j=1}^{N_x}$.
\end{algorithmic}
\end{algorithm}

\section{Consistency and stability analysis of ParaSNF}\label{sec:analysis}

In this section, we establish the consistency of ParaSNF
and derive finite-time stability estimates that quantify
the effects of tangent approximation and regression
errors on the accuracy of the score, velocity, and density.
Throughout this section, we assume that the Fokker--Planck
equation \eqref{eq:FP} and the ParaSNF dynamics are
well posed on $[0,T]$, with sufficient regularity and
decay at infinity.
We consider exact carried score
initialization $s_0=\nabla_x\log\rho_0(x_0)$ and
undamped score transport ($\eta_d=0$).

\subsection{Consistency of the parameter dynamics}
\label{subsec:consistency}

We first show that ParaSNF recovers the exact solution
of the Fokker--Planck equation when the initial score
is exact and the tangent residual vanishes.

\begin{theorem}[Consistency]\label{thm:consistency}
Assume that $S_{\theta_0}=\nabla_x\log\rho_0$, $-h_t\in\mathcal T_t$, and that the population least-squares problem
\eqref{eq:parasnf_parameter_update} is solved exactly
for all $t\in[0,T]$. Then, for every $t\in[0,T]$,
\[
    \rho_t=\rho_t^*,\quad
    S_{\theta_t}=s_t^*,\quad \text{and}\quad
    f_t=f_t^* \quad \rho^*_t\text{-a.e.}
\]
\end{theorem}

\begin{proof}
By the exact solution of the population least-squares
problem and the assumption $-h_t\in\mathcal T_t$, we have $p_t=(I-\Pi_t)h_t=0$. It follows from \eqref{eq:tangent_residual_dynamics}
and the exact initial score representation that
\[
    \dot\delta_t=-\kappa\delta_t,
    \qquad \delta_0=0.
\]
Consequently, $\delta_t=0$ for all $t\in[0,T]$.
Moreover, subtracting \eqref{eq:parametric_score_ode}
from \eqref{eq:carried_score_ode} yields
\[
    \dot\zeta_t=-\nabla_x f_t(x_t)^\top\zeta_t,
    \qquad \zeta_0=0,
\]
which implies that $\zeta_t=0$ for all $t\in[0,T]$.
Therefore,
\begin{equation}\label{eq:consistency_exact_matching}
    S_{\theta_t}=\nabla_x\log\rho_t,
    \qquad
    f_t=b(t,\cdot)-D\nabla_x\log\rho_t.
\end{equation}
Substituting \eqref{eq:consistency_exact_matching}
into the continuity equation
\eqref{eq:learned_continuity}, we obtain
\[
    \partial_t\rho_t+\nabla_x\cdot(b\rho_t)
    =\nabla_x\cdot(D\nabla_x\rho_t).
\]
Since $\rho_t$ and $\rho_t^*$ satisfy the same
Fokker--Planck equation with the same initial density,
uniqueness implies that $\rho_t=\rho_t^*$.
The equalities $S_{\theta_t}=s_t^*$ and $f_t=f_t^*$
then follow from \eqref{eq:consistency_exact_matching}.
\end{proof}

\subsection{Finite-time stability}
\label{sec:parasnf_velocity_stability}
We now quantify the effect of tangent approximation
and regression errors on the accuracy of ParaSNF and establish its stability.

By the orthogonality of $\Pi_t$, the tangent residual satisfies
\[
    \varepsilon_t^2:=\|p_t\|_t^2
    =\|(I-\Pi_t)h_t\|_t^2
    +\|A_t\dot\theta_t+\Pi_t h_t\|_t^2,
\]
where the two terms represent the squared tangent approximation
and regression errors, respectively.
Define $\Lambda:=\lambda_{\max}(D)$ and
\[
    B_\kappa(t)
    :=e^{-\kappa t}\|\delta_0\|_0
    +\int_0^t e^{-\kappa(t-s)}\varepsilon_s\,ds.
\]
To compare the generated density $\rho_t$ with the
exact density $\rho_t^*$, introduce the relative entropy,
relative score, and velocity error
\[
    H_t:=D_{\mathrm{KL}}(\rho_t\|\rho_t^*),
    \qquad
    q_t:=\nabla_x\log\frac{\rho_t}{\rho_t^*},
    \qquad
    w_t:=f_t-f_t^*,
\]
and the weighted seminorm
$\|u\|_{t,D^\dagger}^2
:=\mathbb E_{\rho_t}[u^\top D^\dagger u]$.

\begin{theorem}[Finite-time stability]
\label{thm:parasnf_velocity_stability}
Assume that $\|\delta_0\|_0<\infty$ and
$\varepsilon\in L^1(0,T)$.
Then, for every $t\in[0,T]$, the score matching
discrepancy $\delta_t$ and the geometric velocity-matching error $e_t$ satisfy
\begin{equation}\label{eq:consistency_velocity_error}
    \|\delta_t\|_t\leq B_\kappa(t), \quad
    e_t=-D\delta_t,
    \quad
    \|e_t\|_t\leq\Lambda B_\kappa(t).
\end{equation}
Moreover,
\begin{equation}\label{eq:parasnf_transient_velocity_identity}
\begin{aligned}
 2H_t+\int_0^t\!\big(\|w_s\|_{s,D^\dagger}^2+
\|D^{1/2}q_s\|_s^2\big)\,ds
 =\int_0^t\|D^{1/2}\delta_s\|_s^2\,ds
 \le\Lambda\int_0^t B_\kappa(s)^2\,ds ,
\end{aligned}
\end{equation}
where $\|w_t\|_{t,D^\dagger}^2
=\|D^{1/2}(S_{\theta_t}-s_t^*)\|_t^2$.
\end{theorem}
\begin{proof}
By the evolution equation for $\delta_t$ in
\eqref{eq:tangent_residual_dynamics}, we have
\[
    \delta_t=e^{-\kappa t}\delta_0
    +\int_0^t e^{-\kappa(t-s)}p_s(x_s)\,ds.
\]
Taking the $L^2$ norm with respect to $x_0\sim\rho_0$
and applying Minkowski's integral inequality, together
with $x_s\sim\rho_s$, yields
\[
    \|\delta_t\|_t
    \leq e^{-\kappa t}\|\delta_0\|_0
    +\int_0^t e^{-\kappa(t-s)}\|p_s\|_s\,ds
    =B_\kappa(t).
\]
Moreover, subtracting \eqref{eq:parametric_score_ode}
from \eqref{eq:carried_score_ode} yields $\dot\zeta_t=-\nabla_x f_t(x_t)^\top\zeta_t$. Thus, $\zeta_0=0$ implies $\zeta_t=0$ for all $t\in[0,T]$. Therefore, $e_t(x_t)=-D(\delta_t+\zeta_t)$ becomes $e_t=-D\delta_t$, and
\[
    \|e_t\|_t
    \leq\Lambda\|\delta_t\|_t
    \leq\Lambda B_\kappa(t),
\]
which proves \eqref{eq:consistency_velocity_error}. Then, $w_t=-D(S_{\theta_t}-s_t^*)$ implies
\[
    \|w_t\|_{t,D^\dagger}^2
    =\|D^{1/2}(S_{\theta_t}-s_t^*)\|_t^2, \quad 
    \|e_t\|_{t,D^\dagger}^2
    =\|D^{1/2}\delta_t\|_t^2
    \leq\Lambda B_\kappa(t)^2.
\]
Using the continuity equations for $\rho_t$ and $\rho_t^*$, we obtain
\begin{align*}
    \dot H_t&=\int \partial_t\rho_t
    \log\frac{\rho_t}{\rho_t^*}\,dx
    -\int\frac{\rho_t}{\rho_t^*}
    \partial_t\rho_t^*\,dx\\
    &=-\int\nabla_x\cdot(\rho_t f_t)
    \log\frac{\rho_t}{\rho_t^*}\,dx
    +\int\frac{\rho_t}{\rho_t^*}
    \nabla_x\cdot(\rho_t^*f_t^*)\,dx\\
    &=\int\rho_t f_t^\top
    \nabla_x\log\frac{\rho_t}{\rho_t^*}\,dx
    -\int\rho_t^*(f_t^*)^\top
    \nabla_x\left(\frac{\rho_t}{\rho_t^*}\right)\,dx\\
    &=\int(f_t-f_t^*)^\top q_t\,\rho_t\,dx=\int w_t^\top q_t\,\rho_t\,dx=\int e_t^\top q_t\,\rho_t\,dx
    -\|D^{1/2}q_t\|_t^2.
\end{align*}
Since $w_t=e_t-Dq_t$, $e_t\in\operatorname{Ran}(D)$,
and $DD^\dagger D=D$, expanding the square gives
\[
    \|w_t\|_{t,D^\dagger}^2
    =\|e_t\|_{t,D^\dagger}^2
    -2\int e_t^\top q_t\,\rho_t\,dx
    +\|D^{1/2}q_t\|_t^2.
\]
Combining the above two identities yields
\[
    2\dot H_t
    +\|w_t\|_{t,D^\dagger}^2
    +\|D^{1/2}q_t\|_t^2=\|e_t\|_{t,D^\dagger}^2
    =\|D^{1/2}\delta_t\|_t^2.
\]
Integrating over $[0,t]$ and using $H_0=0$
proves \eqref{eq:parasnf_transient_velocity_identity}.
\end{proof}

If $D\succ0$, then \eqref{eq:parasnf_transient_velocity_identity} implies
\[
 \int_0^T\|S_{\theta_t}-s_t^*\|_t^2\,dt
 \le\frac{\Lambda}{\lambda_{\min}(D)}\int_0^T B_\kappa(t)^2\,dt .
\]
If $\delta_0=0$ and $\varepsilon_t\leq\bar\varepsilon$
almost everywhere, then for $\kappa>0$,
\[
    B_\kappa(t)
    \leq\bar\varepsilon\frac{1-e^{-\kappa t}}{\kappa}
    \leq\bar\varepsilon\min\{t,1/\kappa\},
\]
and $B_0(t)\leq\bar\varepsilon t$ for $\kappa=0$. Hence, the velocity error satisfies
\[
    \left(\frac1T\int_0^T\|w_t\|_t^2\,dt\right)^{1/2}
    \leq\Lambda\bar\varepsilon
    \begin{cases}
        T/\sqrt{3}, & \kappa=0,\\
        \min\{T/\sqrt{3},1/\kappa\}, & \kappa>0.
    \end{cases}
\]
This estimate shows that feedback can reduce the
accumulation of errors over long time intervals.

\section{Numerical examples}\label{sec:numerics}

We consider three numerical examples to investigate the accuracy,
stability, and computational efficiency of ParaSNF.
The first example is a high-dimensional interacting
Ornstein--Uhlenbeck process with an analytical solution,
which allows us to test the convergence rates and computational scalability.
The second example is underdamped Langevin
dynamics with a double-well potential, where we assess a fixed-feature
neural network and the effectiveness of carried-score damping.
The third example is a three-dimensional
Fokker--Planck equation with an evolving double-wing spiral distribution.
We set $\eta_d=0$ except in Section~\ref{subsec:uld_double_well}. All numerical experiments were implemented in Python and
performed on a Lenovo ThinkPad X1 laptop equipped with a
10-core Intel Core i7-1365U processor and 32 GB of RAM.

We measure the relative $L^2(\rho_t^*)$ error of the
parametric score by
\begin{equation}\label{eq:numerical_model_score_reference}
E_{\rm model}^*(t)
:=
\left(
\frac{
\mathbb E_{X\sim\rho_t^*}
\left[|S_{\theta_t}(X)-s_t^*(X)|^2\right]
}{
\mathbb E_{X\sim\rho_t^*}
\left[|s_t^*(X)|^2\right]
}
\right)^{1/2}.
\end{equation}
This quantity is evaluated analytically or approximated
using $N_{\rm eval}$ independent samples from $\rho_t^*$.

We also evaluate the relative root-mean-square (RMS) score
error at the generated particle locations,
\begin{equation}\label{eq:numerical_particle_score_error}
E_Q(t)
:=
\left(
\frac{
\sum_j|Q_t^{(j)}-s_t^*(x_t^{(j)})|^2
}{
\sum_j|s_t^*(x_t^{(j)})|^2
}
\right)^{1/2},
\end{equation}
where $Q_t^{(j)}=S_{\theta_t}(x_t^{(j)})$ and
$Q_t^{(j)}=s_t^{(j)}$ give the parametric score error
$E_{\rm model}(t)$ and the carried score error
$E_{\rm carried}(t)$, respectively.

\subsection{High-dimensional interacting Ornstein--Uhlenbeck process}
\label{subsec:interacting_OU}

\begin{sloppypar}
We consider $N$ interacting particles in $\mathbb R^2$. Their joint position $X_t\in\mathbb R^n$, $n=2N$, satisfies
\end{sloppypar}
\begin{equation}\label{eq:interacting_OU}
 dX_t=BX_t\,dt+\sqrt{2\varepsilon}\,dW_t,\qquad
 B=I_N\otimes(-K+\omega J)-\gamma L_N\otimes I_2,
\end{equation}
where $K=\operatorname{diag}(0.5,1.5)$, $J=\left(\begin{smallmatrix}0&-1\\1&0\end{smallmatrix}\right)$, and $(L_Nz)_i=2z_i-z_{i-1}-z_{i+1}$
with periodic indexing. We set $(\omega,\gamma,\varepsilon)=(2,0.8,0.5)$.
Starting from $\mathcal N(0,\Sigma_0)$ with $\Sigma_0=0.5I_n$,
the solution remains Gaussian with covariance $\Sigma_t$ and score
$s_t^*(x)=-\Sigma_t^{-1}x$, where
\begin{equation}\label{eq:interacting_OU_covariance}
\Sigma_t=\Sigma_\infty+e^{Bt}(\Sigma_0-\Sigma_\infty)e^{B^\top t}.
\end{equation}
The stationary covariance $\Sigma_\infty$ satisfies the Lyapunov equation $B\Sigma_\infty+\Sigma_\infty B^\top+2\varepsilon I_n=0$.

We take $S_{\theta_t}(x)=-P_{\theta_t}x$, with all $n(n+1)/2$
independent entries of the symmetric matrix
$P_{\theta_t}\in\RR^{n\times n}$ as parameters.
The induced velocity is $f_t(x)=F_tx$, where
$F_t=B+\varepsilon P_{\theta_t}$.
For this linear parametrization, the tangent projection
can be computed efficiently by solving a Sylvester equation
without assembling the full Jacobian matrix.
The derivation is provided in
Appendix~\ref{supp:sec:sylvester}.
Unless otherwise specified, the numerical experiments use
$n=100$, $N_x=1024$, $T=5$, and $\kappa=5$.
The initial particles are sampled independently from $\rho_0$,
with $P_{\theta_0}=2I_n$ and $s_0^{(j)}=-2x_0^{(j)}$.
In addition to $E_{\rm model}^*(T)$
and $E_{\rm carried}(T)$, we also evaluate the relative covariance error
$E_\Sigma(t)=\|\widehat\Sigma_t-\Sigma_t\|_F/\|\Sigma_t\|_F$, where 
$\widehat\Sigma_t=\Phi_t\Sigma_0\Phi_t^\top$
and $\dot\Phi_t=F_t\Phi_t$ with $\Phi_0=I_n$. This ODE formula allows us to evaluate the covariance without
estimating it from the empirical particle distribution.

\begin{table}[tbp]
\caption{Terminal relative errors and numbers of tangent projections
for $n=100$ and $\kappa=5$. Errors are reported as fractions.}
\label{tab:interacting_OU_convergence}
\centering
\small
\setlength{\tabcolsep}{4pt}
\begin{tabular}{lrrrrr}
\hline
Method & $\Delta t$ & Projections & $E_{\rm model}^*(T)$
& $E_{\rm carried}(T)$ & $E_\Sigma(T)$\\
\hline
Euler & 0.0200 & 250   & $3.08\times10^{-3}$ & $4.53\times10^{-2}$ & $4.73\times10^{-1}$\\
      & 0.0100 & 500   & $1.54\times10^{-3}$ & $2.30\times10^{-2}$ & $2.14\times10^{-1}$\\
      & 0.0050 & 1000  & $7.69\times10^{-4}$ & $1.16\times10^{-2}$ & $1.02\times10^{-1}$\\
      & 0.0025 & 2000  & $3.84\times10^{-4}$ & $5.82\times10^{-3}$ & $4.97\times10^{-2}$\\
      & 0.0005 & 10000 & $7.69\times10^{-5}$ & $1.17\times10^{-3}$ & $9.75\times10^{-3}$\\
\hline
RK2   & 0.0200 & 500  & $5.96\times10^{-5}$ & $9.84\times10^{-4}$ & $2.58\times10^{-4}$\\
      & 0.0100 & 1000 & $1.49\times10^{-5}$ & $2.44\times10^{-4}$ & $5.88\times10^{-5}$\\
      & 0.0050 & 2000 & $3.71\times10^{-6}$ & $6.08\times10^{-5}$ & $1.44\times10^{-5}$\\
      & 0.0025 & 4000 & $9.26\times10^{-7}$ & $1.52\times10^{-5}$ & $3.61\times10^{-6}$\\
\hline
\end{tabular}
\end{table}

Table~\ref{tab:interacting_OU_convergence} shows first-order
convergence for forward Euler and second-order convergence for
explicit midpoint RK2. The RK2 scheme is more robust in
capturing the covariance evolution. At $\Delta t=0.005$, the
relative covariance error decreases from $10.19\%$ for Euler to
$1.44\times10^{-5}$ for RK2.
Even at the same computational budget of $2000$ tangent
projections, RK2 reduces the covariance error by more than
three orders of magnitude compared with Euler.

\begin{figure}[tbp]
\centering
\includegraphics[width=\linewidth]{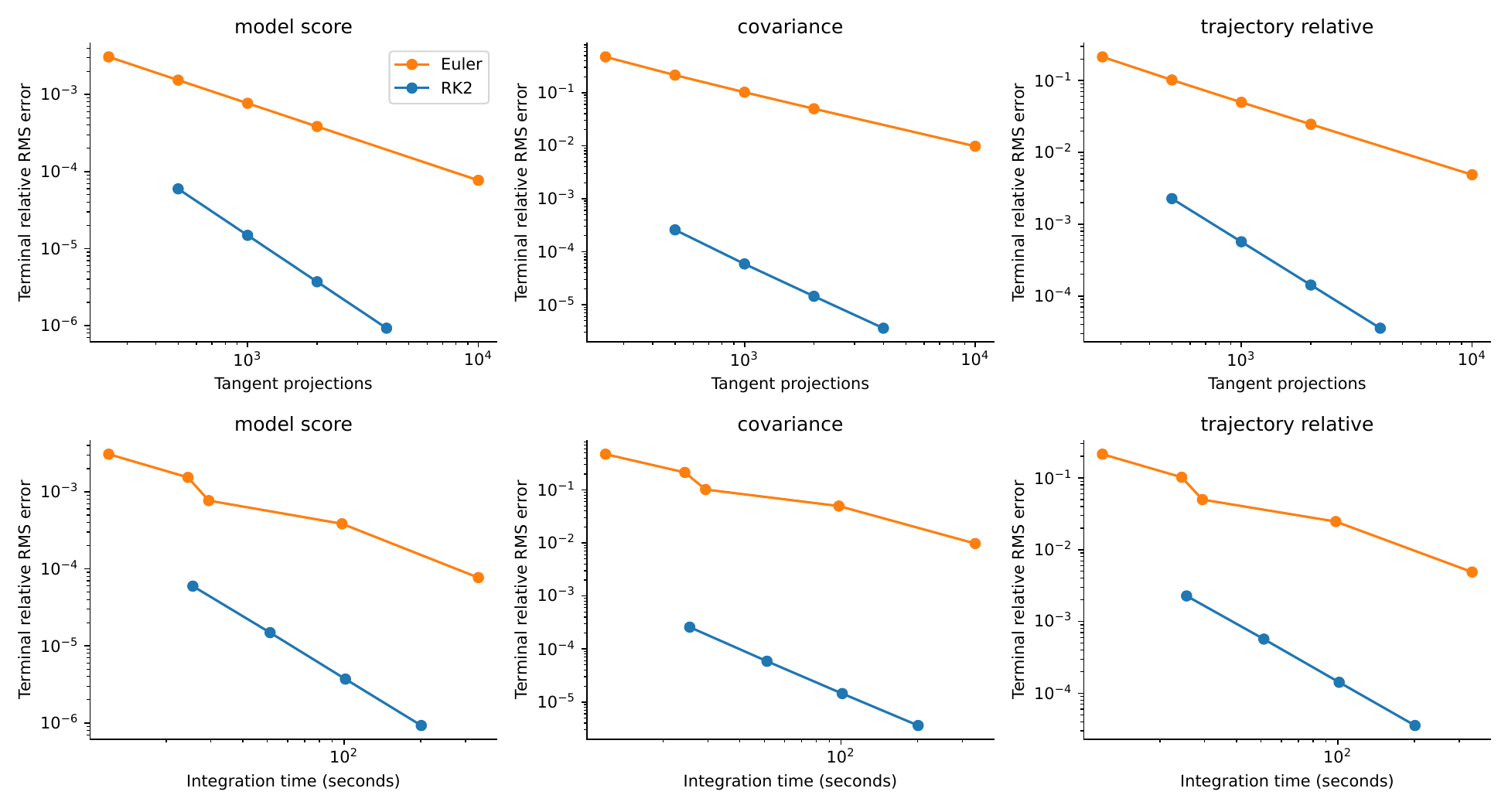}
\caption{Terminal errors versus tangent projections and single-threaded
CPU time for $n=100$. The relative trajectory error compares particles
with reference trajectories from the same initial samples, normalized
by the RMS magnitude of the reference positions.}
\label{fig:interacting_OU_work_precision}
\end{figure}

Figure~\ref{fig:interacting_OU_work_precision} further illustrates
the computational efficiency of RK2.
At $\Delta t=0.005$, RK2 achieves
$E_\Sigma(T)=1.44\times10^{-5}$ in $101.24$ seconds,
whereas Euler with a tenfold smaller step size
$\Delta t=0.0005$ yields $9.75\times10^{-3}$ in $337.10$ seconds.
The feedback term further improves the accuracy of RK2.
At $\Delta t=0.005$, increasing $\kappa$ from $0$ to $5$
reduces the terminal model-score, carried score, and covariance
errors by factors of $9.2$, $7.9$, and $19.1$, respectively.

\begin{table}[tbp]
\caption{Dimension scaling with forward Euler at $\Delta t=0.005$,
$N_x=1024$, and $\kappa=5$.}
\label{tab:interacting_OU_scaling}
\centering
\small
\begin{tabular}{rrrrr}
\hline
$n$ & $d_\theta$ & $E_{\rm model}^*(T)$ & $E_\Sigma(T)$ & Time (s)\\
\hline
20  & 210   & $7.73\times10^{-4}$ & $1.02\times10^{-1}$ & 3.37\\
50  & 1275  & $7.72\times10^{-4}$ & $1.02\times10^{-1}$ & 7.98\\
100 & 5050  & $7.69\times10^{-4}$ & $1.02\times10^{-1}$ & 29.39\\
200 & 20100 & $7.66\times10^{-4}$ & $1.02\times10^{-1}$ & 75.65\\
\hline
\end{tabular}
\end{table}

Table~\ref{tab:interacting_OU_scaling} demonstrates the scalability
of ParaSNF with respect to the state dimension.
At fixed sample size and step size, both the model-score and
covariance errors remain nearly unchanged as $n$ increases
from $20$ to $200$.

\begin{figure}[tbp]
\centering
\includegraphics[width=.89\linewidth]{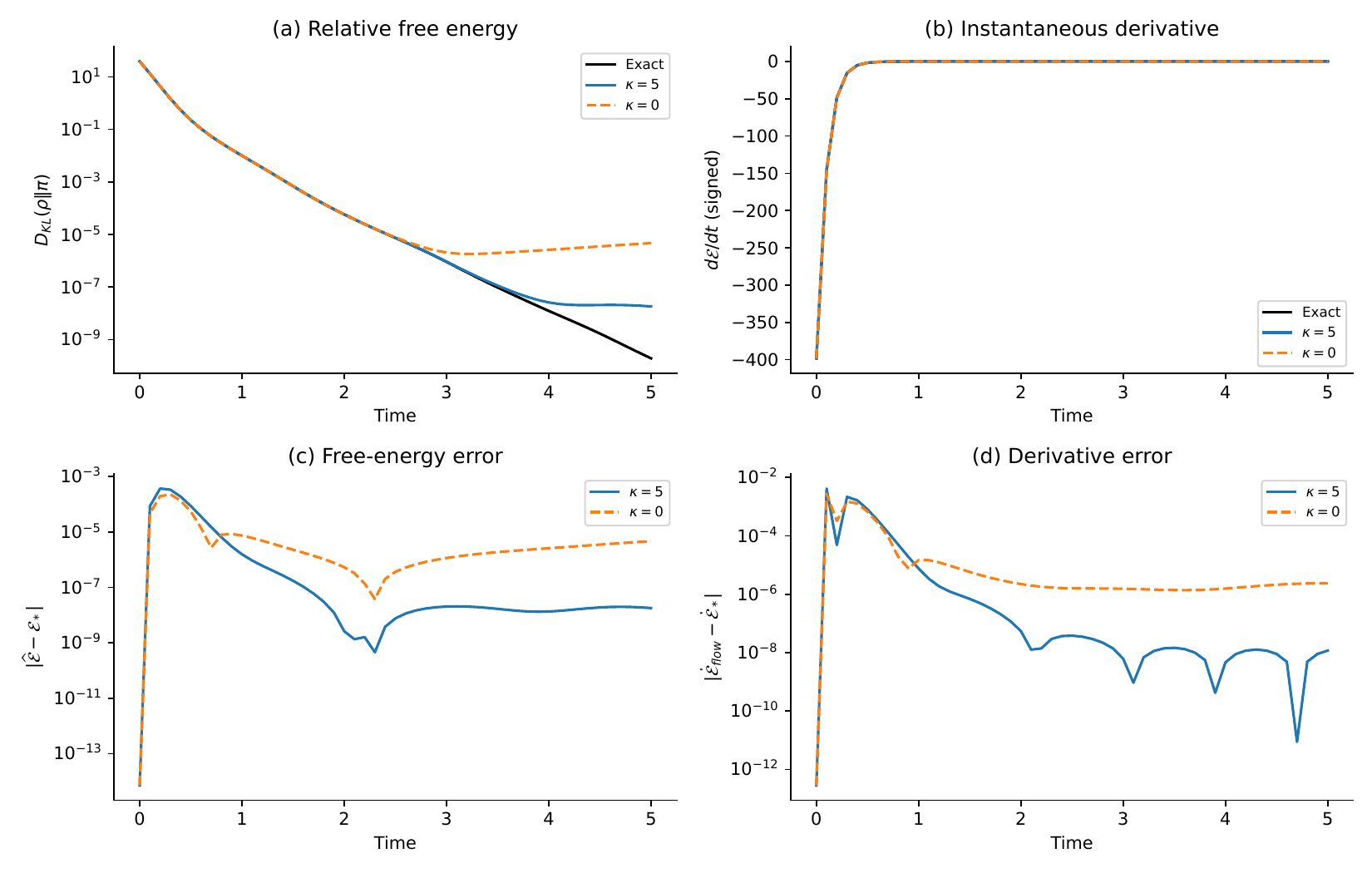}
\caption{Relative free energy and its instantaneous derivative for
$n=100$ with RK2 at $\Delta t=0.005$. The derivative is evaluated
from the learned velocity at each recorded state.
The lower panels show absolute errors relative to the exact solution.}
\label{fig:interacting_OU_free_energy}
\end{figure}

We evaluate \eqref{eq:energy_error_identity} for
$\widehat\rho_t=\mathcal N(0,\widehat\Sigma_t)$ relative to
$\pi=\mathcal N(0,\Sigma_\infty)$ using the geometric score
$-\widehat\Sigma_t^{-1}x$ of the generated density.
Figure~\ref{fig:interacting_OU_free_energy} shows that RK2
accurately captures both the free energy and its instantaneous
derivative. Additionally, the feedback helps correct accumulated errors.
After the initial transient, both errors decay more rapidly with $\kappa=5$ than with $\kappa=0$, and their final
values are more than $100$ times smaller.

\subsection{Underdamped Langevin dynamics}
\label{subsec:uld_double_well}

We next study how errors in the carried score affect the evolution
of a non-Gaussian density under degenerate diffusion.
Consider the underdamped Langevin dynamics
\begin{equation}\label{eq:uld_sde}
 dX_t=V_t\,dt,\qquad
 dV_t=-\bigl(U'(X_t)+\gamma V_t\bigr)\,dt
       +\sqrt{2\gamma/\beta}\,dW_t,
\end{equation}
where $X_t,V_t\in\mathbb R$, $U(x)=(x^2-1)^2/4$,
$\gamma=1$, and $\beta=2$.
The initial law is $\mathcal N(0,\Sigma_0)$ with
$\Sigma_0=\left(\begin{smallmatrix}0.25&0.05\\0.05&0.5\end{smallmatrix}\right)$.
The invariant density $\pi(x,v)\propto\exp[-\beta(U(x)+v^2/2)]$
has two position modes at $x=\pm1$.

For $z=(x,v)^\top\in\mathbb R^2$, we use a shallow network
with $L=96$ fixed features,
\begin{equation}\label{eq:uld_score_model}
 S_\theta(z)=Az+c+\frac{1}{\sqrt L}\sum_{\ell=1}^L
 a_\ell\tanh(w_\ell^\top z+c_\ell),
\end{equation}
where $A\in\mathbb R^{2\times2}$,
$c,a_\ell,w_\ell\in\mathbb R^2$, and $c_\ell\in\mathbb R$.
The hidden weights $w_\ell$ and biases $c_\ell$ are randomly
initialized with standard deviations $0.7$ and $0.3$,
respectively, and remain fixed throughout the simulation.
Only the $198$ coefficients in $A$, $c$, and $\{a_\ell\}$ evolve.
We initialize $A=-\Sigma_0^{-1}$ and all other output
coefficients at zero, so both the model and the carried scores start
from the exact score $-\Sigma_0^{-1}z$.
Since $D=\operatorname{diag}(0,\gamma/\beta)$, the probability flow is
\begin{equation}\label{eq:uld_flow}
 \dot x=v,\qquad
 \dot v=-U'(x)-\gamma v-(\gamma/\beta)S_{\theta_t}^v(x,v).
\end{equation}

We use $N_x=8192$ particles for the tangent projection with $\kappa=5$
and $N_{\rm eval}=32768$ independent particles for evaluation. The regression~\eqref{eq:numerical_tangent_feedback} is solved by truncated SVD with a
relative cutoff of $10^{-6}$, and the coupled system is evolved
to $T=5$ using explicit midpoint RK2 with $\Delta t=5\times10^{-4}$.
We compare two choices of the damping coefficient in~\eqref{eq:numerical_score_damping}, $\eta_d=0$ and $\eta_d=2$. A reference solution is obtained by solving the kinetic Fokker--Planck
equation on $[-4,4]\times[-6,6]$ using a symmetric splitting scheme~\cite{strang1968construction}
on a $512\times768$ grid with time step $\Delta t=0.0025$.
To avoid unreliable score evaluations in low-density
regions, we restrict the sums in
\eqref{eq:numerical_particle_score_error}
to particles satisfying the criteria specified in
Appendix~\ref{supp:sec:uld_reference}.

\begin{figure}[!tbp]
\centering
\includegraphics[width=\linewidth,height=.67\textheight,keepaspectratio]
{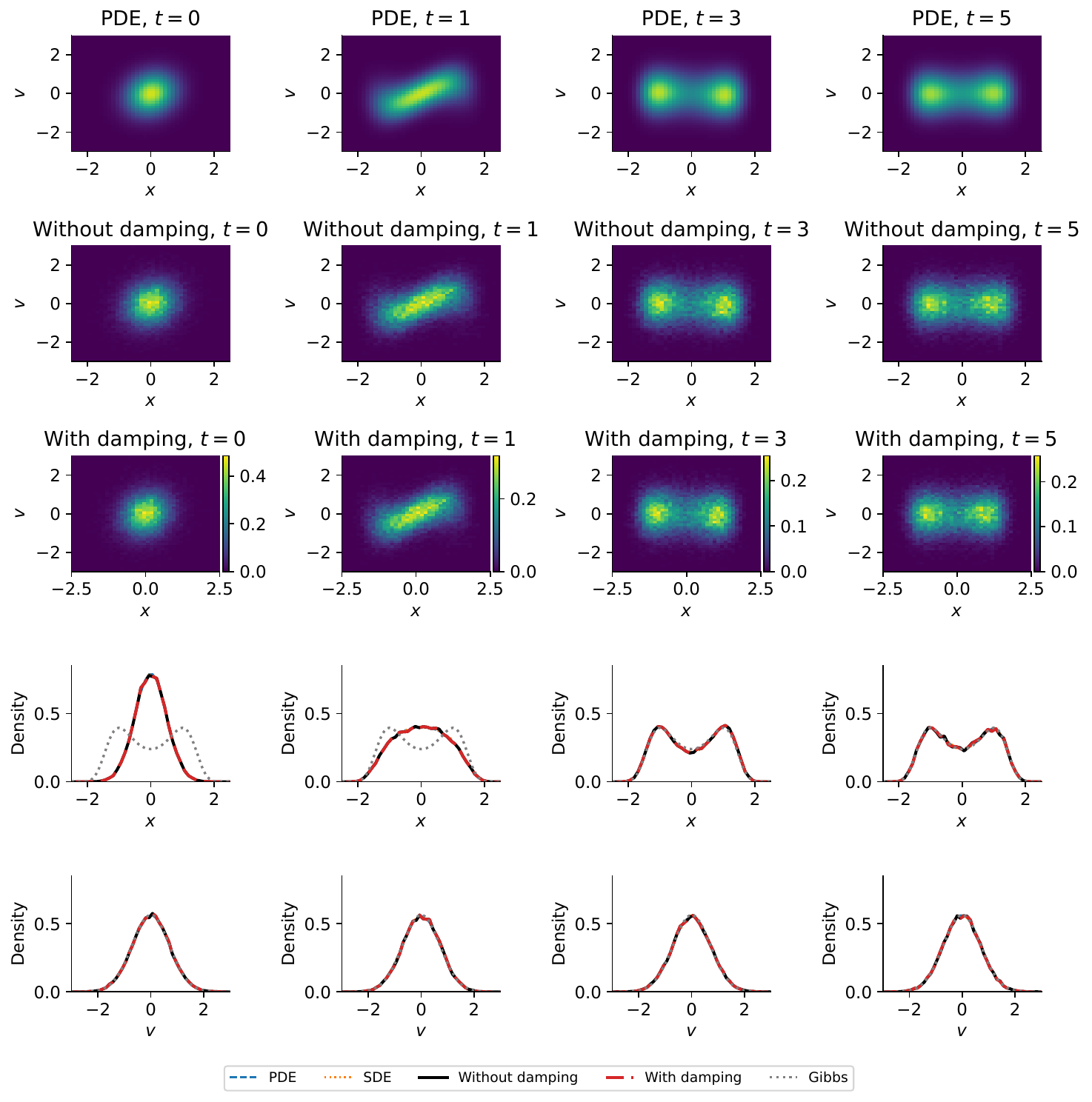}
\caption{Evolution of the joint density and its marginals at
$t=0,1,3,5$. The first three rows show the reference PDE
solution and the ParaSNF approximations without and with damping,
respectively. The last two rows compare the position and velocity
marginals with the reference solutions and the invariant density.}
\label{fig:uld_density_evolution}
\end{figure}

Figure~\ref{fig:uld_density_evolution} shows that ParaSNF captures
the transition from the initial Gaussian distribution to a bimodal
distribution, with similar results obtained with and without damping.
For comparison, we independently simulate $10^5$ particles of
\eqref{eq:uld_sde} using the BAOAB splitting scheme~\cite{leimkuhler2013rational}.
We measure the distribution error by the sliced Wasserstein
distance $\mathrm{SW}_1$, computed as the average of the
one-dimensional Wasserstein-$1$ distances between the projected
empirical distributions along $32$ fixed directions.

\begin{table}[!tbp]
\caption{Terminal score and distribution errors at $T=5$.
The relative RMS score errors are evaluated against the reference
PDE score, with $E_{\rm model}^v$ restricted to the velocity
component. The sliced Wasserstein distance $\mathrm{SW}_1$ is
computed against the reference SDE simulation.}
\label{tab:uld_damped_score}
\centering
\small
\setlength{\tabcolsep}{7pt}
\begin{tabular}{lrrrr}
\hline
Method & $E_{\rm model}$ & $E_{\rm model}^v$ &
$E_{\rm carried}$ & $\mathrm{SW}_1$\\
\hline
Without damping & $5.556\%$ & $1.628\%$ & $30.063\%$ & $0.00652$\\
With damping    & $2.606\%$ & $1.686\%$ &  $2.211\%$ & $0.00701$\\
\hline
\end{tabular}
\end{table}

\begin{figure}[!tbp]
\centering
\includegraphics[width=.8\linewidth]{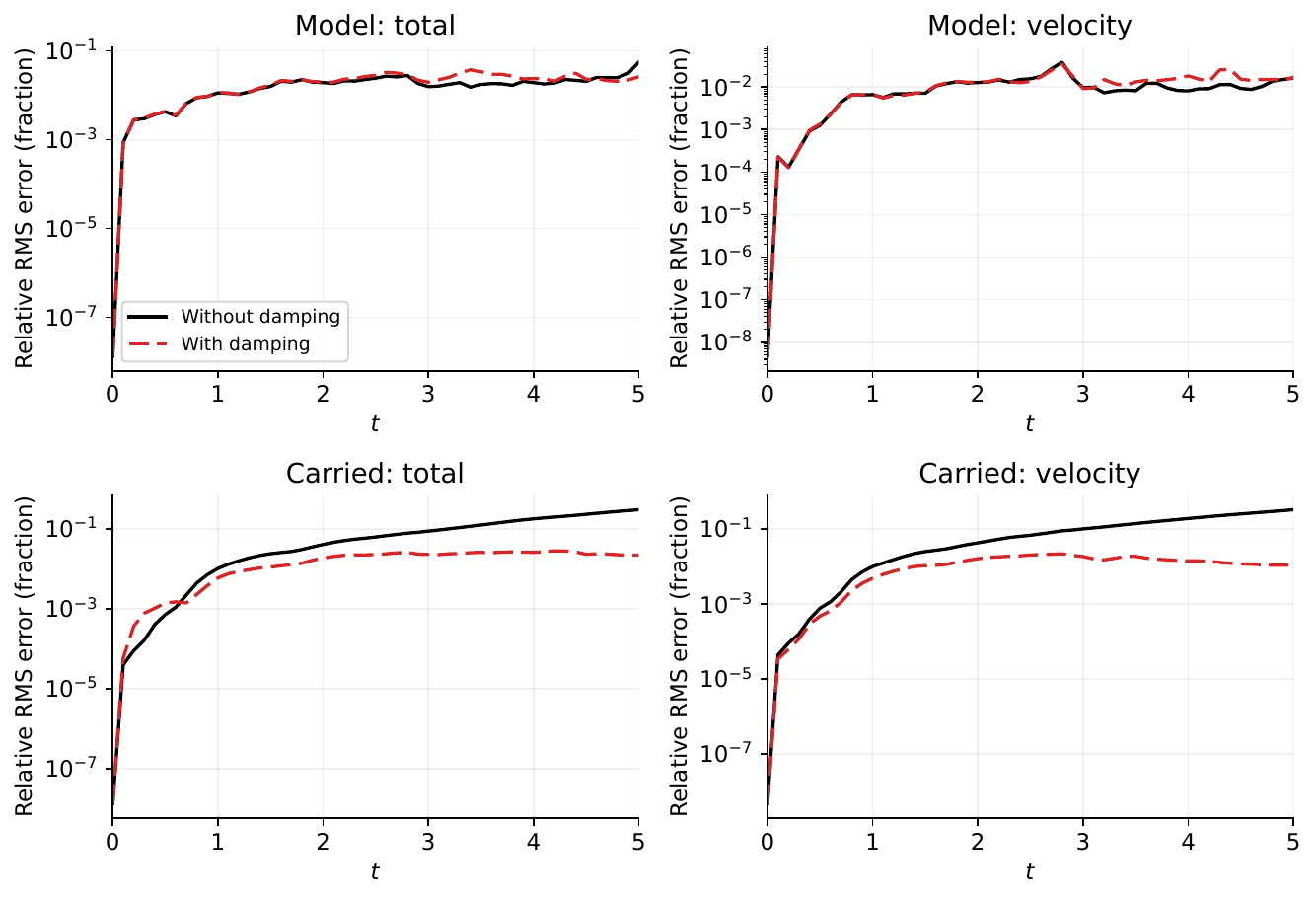}
\caption{Evolution of the relative RMS errors of the parametric
and carried scores with and without damping. The left and right
columns show the errors in the full score and its velocity
component, respectively. Errors are reported as fractions.}
\label{fig:uld_score_errors}
\end{figure}

Figure~\ref{fig:uld_score_errors} and Table~\ref{tab:uld_damped_score}
show that damping effectively suppresses the growth of
the carried score error, reducing its value at $T=5$
from $30.06\%$ to $2.21\%$. Damping also reduces the
terminal parametric score error from $5.56\%$ to $2.61\%$.
Finally, the estimated relative free energy
$\mathcal E(\rho_t)=D_{\rm KL}(\rho_t\|\pi)$ decreases from
$0.5562$ at $t=0$ to below $0.004$ at $T=5$ in both cases,
indicating that the generated distributions approach equilibrium.

\subsection{Evolving double-wing spiral distribution}
\label{subsec:spiral}

We consider a three-di\-men\-sion\-al example with an evolving double-wing
spiral distribution to investigate how ParaSNF propagates initialization
errors arising from score estimation.

Let $U\sim\mathcal N(\mu,\tau^2)$, $V\sim\mathcal N(0,\delta^2)$,
$\xi\sim\mathcal N(0,1)$, and $J$ be independent random variables, with $\mathbb P(J=\pm 1)=1/2$.
Define $r^2=U^2+V^2$, $\phi_t(r)=\beta(t)+k(t)\log\frac{1+r^2}{1+\mu^2}$, and
\[
 \binom{p}{q}
 =
 \begin{pmatrix}
 \cos\phi_t(r) & -\sin\phi_t(r)\\
 \sin\phi_t(r) & \cos\phi_t(r)
 \end{pmatrix}
 \binom{U}{V}.
\]
The reference distribution $\rho_t^*$ is the law of
\begin{equation}\label{eq:spiral_map}
 G_{J,t}(U,V,\xi)=
 \begin{pmatrix}
 J(c(t)+p)\\
 J\bigl(a_1(c(t)+p)+a_2q+a_3(r^2-\mu^2)+\sigma(t)\xi\bigr)\\
 q
 \end{pmatrix}.
\end{equation}
Let $\rho_{j,t}$ denote the density of $G_{j,t}(U,V,\xi)$
and $v_{j,t}=(\partial_tG_{j,t})\circ G_{j,t}^{-1}$ for $j=\pm1$.
We choose
\[
 D=2I_3,\qquad
 b(t,x)=f_t^*(x)+2\nabla_x\log\rho_t^*(x),\qquad
 f_t^*=\frac{\sum_{j=\pm1}\rho_{j,t}v_{j,t}}
              {\sum_{j=\pm1}\rho_{j,t}},
\]
so that $\rho_t^*$ solves the corresponding Fokker--Planck equation.
The random sign $J$ selects one of the two wings, while
$c$, $k$, $\beta$, and $\sigma$ control their separation,
twist, orientation, and thickness, respectively.
We set
\[
 (\mu,\tau,\delta,a_1,a_2,a_3)
 =(1.8,0.72,0.22,0.65,0.22,0.20)
\]
and prescribe the time-dependent parameters
\[
\begin{aligned}
 c(t)&=2.6+0.25\sin(0.7t), &
 k(t)&=5.2+0.6\sin t,\\
 \beta(t)&=\pi+0.45\sin(0.8t), &
 \sigma(t)&=0.14[1+0.2\sin(1.3t)].
\end{aligned}
\]

We parametrize $S_\theta=\nabla\log q_\theta$, where
$q_\theta$ is the density induced by \eqref{eq:spiral_map}.
We consider two parametrizations:
the standard parametrization with
$\theta=(\log c,k,\beta,\log\sigma)$
and the expanded parametrization with six more parameters
$(\log\mu,\allowbreak\log\tau,\allowbreak\log\delta,\allowbreak a_1,\allowbreak a_2,\allowbreak a_3)$.
Given $N_{\rm fit}=65{,}536$ samples from $\rho_0^*$, we
initialize the parameters by maximum likelihood estimation
on a subset of $8192$ samples and subsequently refine them
by implicit score matching \eqref{eq:numerical_initial_score_matching}.
We use the forward Euler scheme with $\Delta t=1.25\times10^{-4}$
and $N_x=8192$ particles for the tangent projection over $[0,5]$.
We employ adaptive ridge regularization to control
the condition number of the Gram matrix, as detailed
in Appendix~\ref{supp:sec:spiral_parameters}.
The expanded run with $\kappa=5$ took $5.54$ hours for $40{,}000$ steps.

\begin{figure}[!tbp]
\centering
\includegraphics[width=\linewidth]{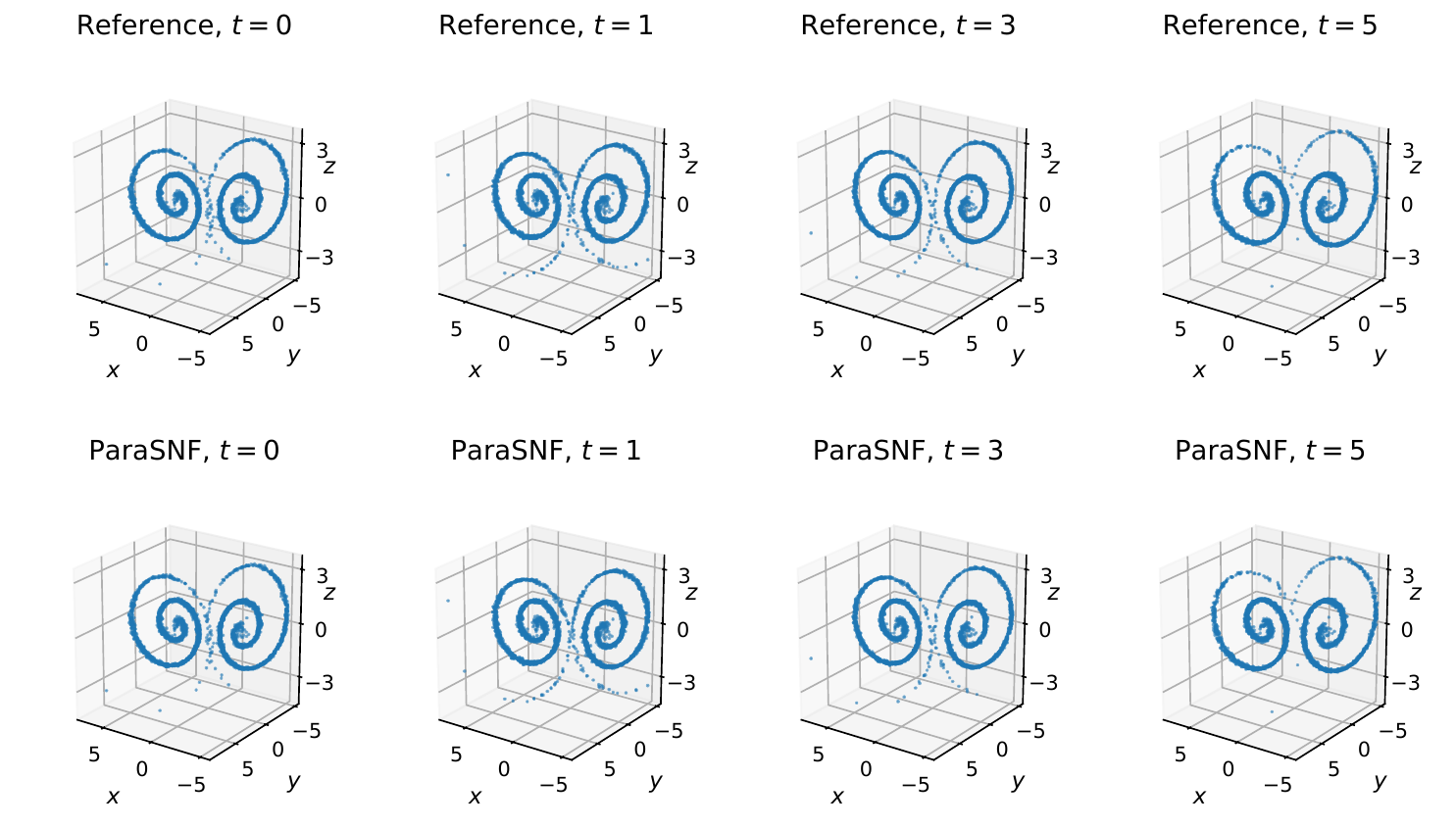}
\caption{Reference and ParaSNF particles at $t=0,1,3,5$ for the
expanded parametrization with $\kappa=5$. Both flows start from
the same samples and are shown at the same scale.}
\label{fig:spiral_evolution}
\end{figure}

Figure~\ref{fig:spiral_evolution} shows that ParaSNF captures the
changing orientation and twist of both wings. 
We measure the trajectory error by
\[
 E_X(t)=\left(
 \frac{1}{N_x}\sum_{j=1}^{N_x}
 |x_t^{(j)}-x_t^{*,(j)}|^2
 \right)^{1/2},
\]
where the reference trajectories satisfy
$\dot x_t^{*,(j)}=f_t^*(x_t^{*,(j)})$
with the same initial conditions as the numerical trajectories
and are computed using the eighth-order Runge--Kutta method DOP853~\cite{hairer1993solving}.
We estimate $E_{\rm model}^*(t)$ using $N_{\rm eval}=32{,}768$ independent samples
from $\rho_t^*$ at each evaluation time.

\begin{table}[!tbp]
\caption{Initial and terminal score errors and terminal paired
trajectory RMS error at $T=5$. Only the carried score column is
expressed as a percentage.}
\label{tab:spiral_feedback}
\centering
\small
\setlength{\tabcolsep}{4pt}
\begin{tabular}{lcrrrr}
\hline
Model & $\kappa$ & $E_{\rm model}^*(0)$ & $E_{\rm model}^*(T)$
& $E_{\rm carried}(T)$ & $E_X(T)$\\
\hline
Standard & 0 & $8.06\times10^{-3}$ & $9.38\times10^{-7}$ & $1.279\%$ & $6.11\times10^{-4}$\\
         & 5 & $8.06\times10^{-3}$ & $1.08\times10^{-6}$ & $0.907\%$ & $5.72\times10^{-4}$\\
Expanded & 0 & $1.10\times10^{-2}$ & $4.13\times10^{-6}$ & $2.177\%$ & $1.75\times10^{-3}$\\
         & 5 & $1.10\times10^{-2}$ & $3.51\times10^{-6}$ & $1.321\%$ & $9.11\times10^{-4}$\\
\hline
\end{tabular}
\end{table}

\begin{figure}[!tbp]
\centering
\includegraphics[width=\linewidth,trim=0 220bp 0 0,clip]{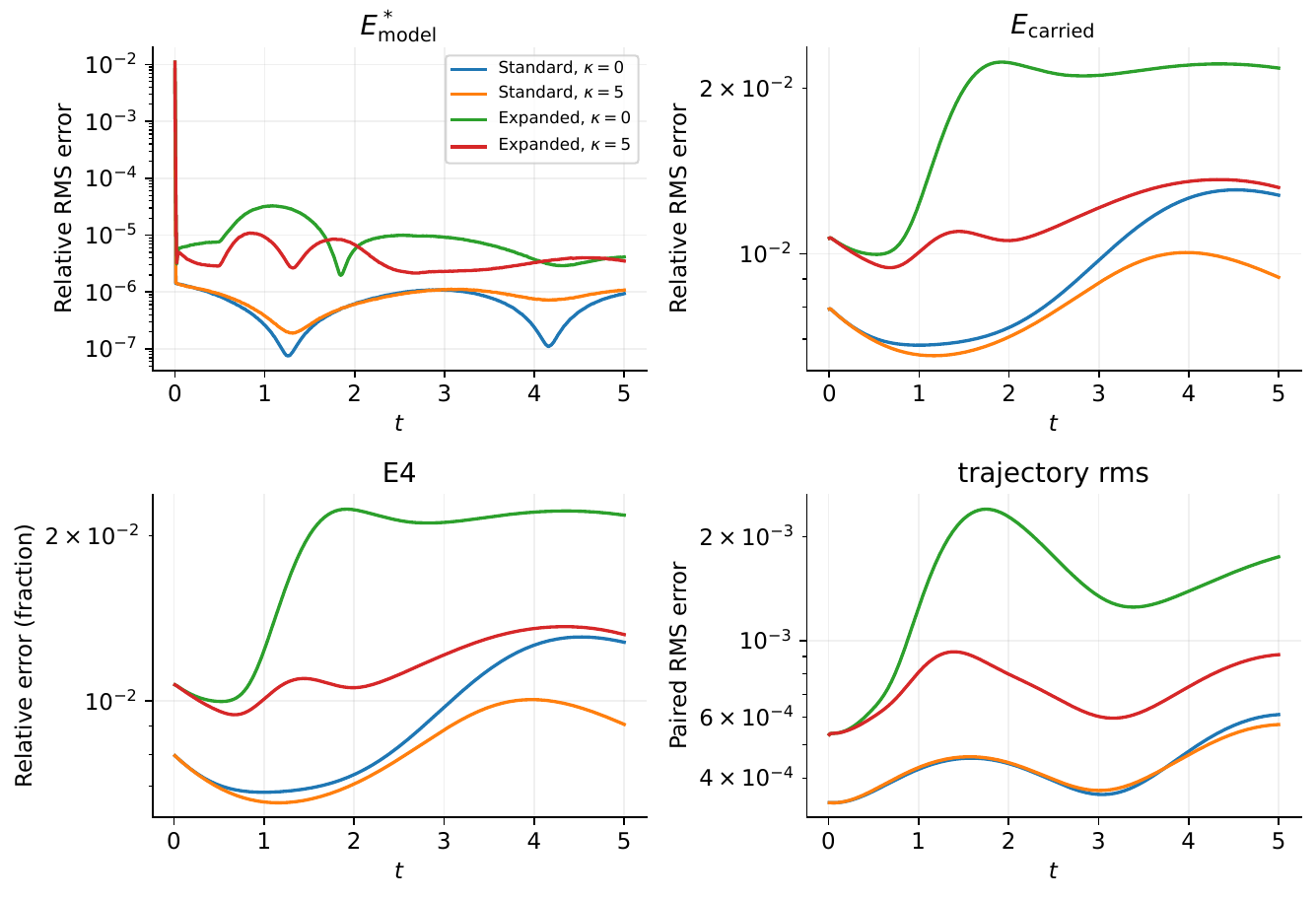}
\caption{Relative RMS errors of the parametric score
$E_{\rm model}^*$ (left) and carried score $E_{\rm carried}$
(right) with and without feedback for both parametrizations.}
\label{fig:spiral_feedback}
\end{figure}

The model-score error drops rapidly in all four runs
(Figure~\ref{fig:spiral_feedback}). For the expanded model with
$\kappa=5$, it falls from $1.10\times10^{-2}$ to $3.51\times10^{-6}$. At $T=5$, the absolute error in each of the ten
physical parameters is below $8\times10^{-7}$.
The feedback has a clearer effect on the carried scores and trajectories
(Table~\ref{tab:spiral_feedback}). For the expanded model, increasing
$\kappa$ from $0$ to $5$ reduces the terminal carried score error by
$39.4\%$ and the paired trajectory error by $47.9\%$. Both errors
also decrease for the standard model.

\section{Conclusion and future directions}
\label{sec:conclusion}

We proposed ParaSNF, a deterministic particle method for solving
Fokker--Planck equations through tangent-space projection of the
score dynamics. The method accommodates nonlinear score
parametrizations while requiring only a linear least-squares
solve at each stage. We established consistency and finite-time
stability of the continuous-time dynamics and introduced feedback
and damping mechanisms to mitigate error accumulation.
Numerical experiments demonstrated the accuracy and scalability
of ParaSNF and the effectiveness of both stabilization mechanisms.

An important direction for future work is to explore more
expressive score para\-met\-ri\-za\-tions, such as fully trainable neural
networks, to accommodate complex evolving distributions with
limited prior knowledge of their geometry. This also calls for
efficient and stable algorithms for solving large-scale
tangent-space projection problems. Another direction is to extend
the stability analysis to the fully discrete algorithm, accounting
for finite-sample and time discretization errors.

\FloatBarrier
\appendix
\section{\texorpdfstring{High-dimensional interacting\\Ornstein--Uhlenbeck process}{High-dimensional interacting Ornstein--Uhlenbeck process}}
\label{supp:sec:ou}

\subsection{Efficient tangent-space projection}
\label{supp:sec:sylvester}
Write $P=P_{\theta_t}$ and $F=B+\varepsilon P$. For the symmetric linear
score, the feedback-adjusted residual at a particle is
\begin{equation}\label{supp:eq:ou_target}
 h^{(j)}=F^\top s_t^{(j)}-PFx_t^{(j)}
       -\kappa\bigl(Px_t^{(j)}+s_t^{(j)}\bigr).
\end{equation}
Indeed, $\nabla_x S_{\theta_t}=-P$ and
$\mathcal C_t(x,s)=-F^\top s$. A symmetric matrix increment $U=\dot P$
induces the tangent score $-Ux$. Thus the empirical problem
\eqref{eq:numerical_tangent_feedback} becomes
\begin{equation}\label{supp:eq:ou_matrix_ls}
 \min_{U=U^\top}\;
 \frac1{N_x}\sum_{j=1}^{N_x}|Ux_t^{(j)}-h^{(j)}|^2
       +\lambda\|U\|_F^2,
\end{equation}
where $\lambda\geq0$ denotes an optional Frobenius penalty. The reported
OU experiments use $\lambda=0$.

Define $C=N_x^{-1}\sum_j x_t^{(j)}(x_t^{(j)})^\top$ and
$H=N_x^{-1}\sum_j h^{(j)}(x_t^{(j)})^\top$. Differentiating the objective
in a symmetric direction $V$ gives
$2\langle UC-H+\lambda U,V\rangle_F$. Its vanishing for every symmetric
$V$ imposes the symmetry constraint through
\begin{equation}\label{supp:eq:sylvester}
 UC+CU+2\lambda U=H+H^\top.
\end{equation}
For $C=Q\operatorname{diag}(c_1,\ldots,c_n)Q^\top$, the implementation
forms $\widetilde H=Q^\top(H+H^\top)Q$ and evaluates
\begin{equation}\label{supp:eq:sylvester_eigen}
 U=Q\widetilde UQ^\top,\qquad
 \widetilde U_{ab}=\frac{\widetilde H_{ab}}{c_a+c_b+2\lambda}.
\end{equation}
We symmetrize $U$ to remove roundoff asymmetry. The unregularized
solve uses the rank threshold $c_a>10^{-12}\max_b c_b$.

Forming $C,H$ and the particle targets costs
$\mathcal O(N_xn^2)$ operations; the dense eigendecomposition and matrix
products cost $\mathcal O(n^3)$. Storage is
$\mathcal O(N_xn+n^2)$, including particles and carried scores. The
$nN_x\times n(n+1)/2$ parameter Jacobian is never assembled. Both RK2
stages recompute $F,C,H$ and the feedback from the stage state.
The exact precision matrix $P_t^*=\Sigma_t^{-1}$ satisfies
\[
 \dot P_t^*=-P_t^*B-B^\top P_t^*-2\varepsilon(P_t^*)^2.
\]
When $P=P_t^*$ and $s_t^{(j)}=-P_t^*x_t^{(j)}$,
we have $h^{(j)}=\dot P_t^*x_t^{(j)}$.
Thus, if $C$ is positive definite and $\lambda=0$,
the empirical tangent projection recovers the exact parameter velocity.

\subsection{Reference solution and numerical quantities}
\label{supp:sec:ou_quantities}
The reference covariances in Section~\ref{subsec:interacting_OU}
are evaluated in ring eigenmodes. For an eigenvalue $\nu_r$ of $L_N$,
the drift block is $B_r=-K+\omega J-\gamma\nu_r I_2$; blockwise Lyapunov
solves and matrix exponentials give $\Sigma_\infty$ and $\Sigma_t$.
The reference fundamental matrix solves
$\dot\Phi_t^*=(B+\varepsilon\Sigma_t^{-1})\Phi_t^*$ with $\Phi_0^*=I_n$,
using DOP853 with relative and absolute tolerances $10^{-11}$ and
$10^{-13}$, respectively. The learned dynamics use dense matrices.

Advancing $\dot\Phi_t=F_t\Phi_t$, $\Phi_0=I_n$, with the particle
integrator gives $\widehat\Sigma_t=\Phi_t\Sigma_0\Phi_t^\top$ without
covariance sampling error.
For $P_t^*=\Sigma_t^{-1}$, the relative model-score error is computed
analytically as
\begin{equation}\label{supp:eq:ou_model_error}
 (E_{\rm model}^*)^2
 =\frac{\operatorname{tr}[(P-P_t^*)\Sigma_t(P-P_t^*)^\top]}
             {\operatorname{tr}(P_t^*)}.
\end{equation}
Carried-score errors compare with $-P_t^*x_t^{(j)}$ at generated particles;
$E_\Sigma$ is the relative Frobenius error. Relative paired-trajectory
errors divide the RMS difference between $\Phi_t x_0$ and $\Phi_t^*x_0$
by the RMS of $\Phi_t^*x_0$, using common initial samples.

For the free-energy diagnostics, put
$R=\Sigma_\infty^{-1}$, $\widehat P=\widehat\Sigma_t^{-1}$, and
$\mathsf Q_t=R-\widehat P$. Then $q_t^\pi(x)=\mathsf Q_t x$, and
\begin{equation}\label{supp:eq:ou_energy}
 \mathcal E(\widehat\rho_t)
 =\tfrac12\bigl(\operatorname{tr}(R\widehat\Sigma_t)-n
       +\log\det\Sigma_\infty-\log\det\widehat\Sigma_t\bigr).
\end{equation}
The instantaneous flow derivative, the nonnegative physical dissipation,
and the signed defect in \eqref{eq:energy_error_identity} are
\begin{equation}\label{supp:eq:ou_energy_terms}
 \begin{aligned}
 \dot{\mathcal E}_{\rm flow}
  &=\tfrac12\operatorname{tr}\bigl[\mathsf Q_t
        (F_t\widehat\Sigma_t+\widehat\Sigma_t F_t^\top)\bigr],\\
 \mathcal D_t&=\varepsilon\operatorname{tr}
        (\mathsf Q_t\widehat\Sigma_t\mathsf Q_t^\top),\\
 \mathcal R_t&=\varepsilon\operatorname{tr}
        [(P-\widehat P)\widehat\Sigma_t\mathsf Q_t^\top].
 \end{aligned}
\end{equation}
Thus $\dot{\mathcal E}_{\rm flow}=-\mathcal D_t+\mathcal R_t$.
These diagnostics use the geometric score $-\widehat P x$.

To avoid cancellation near equilibrium, we whiten with a Cholesky factor
of $\Sigma_\infty$. The energy is $\frac12\sum_a[d_a-\log(1+d_a)]$,
where $d_a$ are the eigenvalues of the whitened covariance difference.
For $|d_a|<10^{-3}$, we evaluate the bracket by
$\sum_{k=2}^{9}(-1)^k d_a^k/k$. Equation~\eqref{supp:eq:ou_energy_terms}
gives instantaneous derivatives; finite differences use output spacing $0.1$.

\subsection{Additional comparisons}
\label{supp:sec:ou_results}
Table~\ref{supp:tab:ou_controls} compares ParaSNF with direct integration
of $f_t^*$ using the same integrator, $n=100$, $N_x=1024$, $T=5$, and
initial sampling seed $42$; ParaSNF uses $\kappa=5$.
The errors of ParaSNF are comparable to those obtained
by directly integrating the exact probability flow,
suggesting that time discretization is the dominant
source of error in this example.

\begin{table}[tbp]
\centering
\begin{tabular}{lrrrrr}
\hline
Method & $\Delta t$ & \multicolumn{2}{c}{$E_\Sigma(T)$}
                    & \multicolumn{2}{c}{Relative trajectory error}\\
 & & ParaSNF & Exact velocity & ParaSNF & Exact velocity\\
\hline
Euler & $0.0005$ & $9.751\times10^{-3}$ & $9.393\times10^{-3}$ & $4.888\times10^{-3}$ & $4.553\times10^{-3}$\\
RK2 & $0.02$ & $2.583\times10^{-4}$ & $2.771\times10^{-4}$ & $2.271\times10^{-3}$ & $2.214\times10^{-3}$\\
RK2 & $0.005$ & $1.443\times10^{-5}$ & $1.667\times10^{-5}$ & $1.422\times10^{-4}$ & $1.386\times10^{-4}$\\
RK2 & $0.0025$ & $3.607\times10^{-6}$ & $4.201\times10^{-6}$ & $3.556\times10^{-5}$ & $3.467\times10^{-5}$\\
\hline
\end{tabular}
\caption{Terminal errors for the learned and prescribed exact-velocity
flows. Values are fractions; reference trajectories use refined DOP853.}
\label{supp:tab:ou_controls}
\end{table}

The relative Sylvester residuals remain below $4.4\times10^{-15}$.
The free-energy identity is satisfied to within $2\times10^{-13}$
at all recorded times for both $\kappa=0$ and $\kappa=5$.

\section{Underdamped Langevin dynamics with a double-well potential}
\label{supp:sec:uld}

\subsection{Fixed-feature score and tangent regression}
\label{supp:sec:uld_network}
For the score family in Section~\ref{subsec:uld_double_well}, the
hidden coordinates are drawn from
$w_\ell\sim\mathcal N(0,0.7^2 I_2)$ and
$c_\ell\sim\mathcal N(0,0.3^2)$ and are then fixed. We use $L=96$
features: $48$ generated with seed $4201$, followed by the first $48$
of a $144$-feature draw with seed $14201$. Each draw uses the PyTorch
double-precision generator, drawing all weights before all biases.
The projection and evaluation initial Gaussian ensembles have
seeds $1234$ and $81234$, respectively. Their initial scores and log
densities are evaluated analytically. The evolving coefficients satisfy
$A_0=-\Sigma_0^{-1}$, $c_0=0$, and $a_{\ell,0}=0$.

Let $u_\ell=w_\ell^\top z+c_\ell$ and
$\phi_\ell=\tanh u_\ell$. With output indices $a$ and spatial indices
$i,k$, the required analytic derivatives are
\begin{equation}\label{supp:eq:ridge_derivatives}
 \begin{aligned}
 \partial_i S_\theta^a
  &=A_{ai}+L^{-1/2}\sum_\ell a_\ell^a(1-\phi_\ell^2)w_{\ell i},\\
 \partial_{ik}S_\theta^a
  &=-2L^{-1/2}\sum_\ell a_\ell^a\phi_\ell(1-\phi_\ell^2)
                 w_{\ell i}w_{\ell k}.
 \end{aligned}
\end{equation}
For $d_v=\gamma/\beta$ and $z=(x,v)$, the velocity derivatives are
\begin{equation}\label{supp:eq:uld_derivatives}
 \begin{aligned}
 \nabla_z f_t&=
 \begin{pmatrix}0&1\\-U''(x)-d_v\partial_xS_{\theta_t}^v&
                         -\gamma-d_v\partial_vS_{\theta_t}^v\end{pmatrix},\\
 \nabla_z\cdot f_t&=-\gamma-d_v\partial_vS_{\theta_t}^v,\qquad
 \nabla_z(\nabla_z\cdot f_t)=-d_v\nabla_z\partial_vS_{\theta_t}^v.
 \end{aligned}
\end{equation}
The implementation reuses the feature activations and their first two
derivatives within each stage.

Write $S_\theta(z)=C^\top\psi(z)$, where
$\psi(z)=(x,v,1,L^{-1/2}\phi_1,\ldots,L^{-1/2}\phi_L)^\top$ and
$C\in\mathbb R^{(L+3)\times2}$. If $\Psi$ stacks the feature rows and
$\mathsf H$ stacks the rows $h_t(z^{(j)},s^{(j)})^\top$, the tangent
problem is the multi-output regression
\begin{equation}\label{supp:eq:uld_regression}
 \min_{\dot C}\|M\dot C+Y\|_F^2,\qquad
 M=\Psi/\sqrt{N_x},\quad Y=\mathsf H/\sqrt{N_x}.
\end{equation}
Given the SVD $M=U\operatorname{diag}(\sigma_a)V^\top$,
we compute the truncated SVD approximation
\[
 \dot C=-V\operatorname{diag}(\sigma_a^+)U^\top Y,
\]
where
$\sigma_a^+=1/\sigma_a$ if $\sigma_a>10^{-6}\sigma_1$, and zero
otherwise. No Gram inverse or Tikhonov penalty is used. The
$8192\times99$ design is factored once for both components, avoiding a
$16384\times198$ Jacobian. For the damped simulation with $\eta_d=2$, the effective
rank of the tangent Jacobian after truncation ranges
from $146$ to $160$, twice the retained rank of $M$.

The target $h_t=\nabla_zS_{\theta_t}f_t-\mathcal C_t(z,s_t)
+\kappa(S_{\theta_t}-s_t)$ uses the undamped operator $\mathcal C_t$;
$\eta_d(S_{\theta_t}-s_t)$ enters only the carried-score equation.
Independent evaluation particles do not enter the regression.
Coefficients, particles, carried scores, and log densities use coupled
RK2 with fresh midpoint fields.

\subsection{Reference solutions and error evaluation}
\label{supp:sec:uld_reference}
The kinetic reference solves
$\partial_t\rho=-v\partial_x\rho+U'(x)\partial_v\rho
+\partial_v(v\rho)+\frac12\partial_{vv}\rho$.
It uses cell-centered grids on $[-4,4]\times[-6,6]$. Denote the
position-transport, force-transport, and Ornstein--Uhlenbeck operators
by $\mathsf X$, $\mathsf V$, and $\mathsf O$, respectively. One
symmetric splitting step~\cite{strang1968construction} applies
\begin{equation}\label{supp:eq:pde_splitting}
 \mathsf X_{h/2}\mathsf V_{h/2}\mathsf O_h
 \mathsf V_{h/2}\mathsf X_{h/2}.
\end{equation}
The first two subflows use Fourier shifts,
$\mathsf X_h\rho(x,v)=\rho(x-hv,v)$ and
$\mathsf V_h\rho(x,v)=\rho(x,v+hU'(x))$, with periodic spectral
boundaries in the corresponding coordinate.

The OU substep uses a conservative exponentially fitted tridiagonal
operator in $v$, with zero flux at the two velocity boundaries. For
an interior face $v_{i+1/2}$, its probability flux is
\begin{equation}\label{supp:eq:pde_flux}
 \begin{aligned}
 J_{i+1/2}&=\frac1{2\Delta v}
       [\mathcal B(-p_i)\rho_i-\mathcal B(p_i)\rho_{i+1}],\\
 p_i&=-2v_{i+1/2}\Delta v,\qquad
 \mathcal B(p)=\frac{p}{e^p-1},\quad\mathcal B(0)=1.
 \end{aligned}
\end{equation}
If $L_v$ is the resulting density generator, the full OU step solves
$(I-hL_v/2)\rho^{\rm new}=(I+hL_v/2)\rho^{\rm old}$ by a banded solve.
The reference applies neither density clipping nor renormalization.
Its reference grid is $512\times768$ with $h=0.0025$ and output spacing $0.1$.

Fourier differentiation gives $\nabla_z\rho$. Bicubic splines interpolate
$\rho$ and its derivatives separately; their ratio gives the reference
score at particles. The accepted set $\mathcal I_t$ consists of finite particles with
interpolated density greater than $10^{-8}$ and
$|x|<4-\frac52\Delta x$, $|v|<6-\frac52\Delta v$.
No low-density score is clipped. The numerical score errors use
\begin{equation}\label{supp:eq:masked_error}
 E_Q(t)=\left(
 \frac{\sum_{j\in\mathcal I_t}|Q_t^{(j)}-s_t^{*,\rm PDE}(z_t^{(j)})|^2}
      {\sum_{j\in\mathcal I_t}|s_t^{*,\rm PDE}(z_t^{(j)})|^2}
 \right)^{1/2}.
\end{equation}
At $T=5$, $32767$ of the $32768$ evaluation particles are accepted in
each of the three schedules considered below. All transported
particles and score variables remain finite. Componentwise errors
use the corresponding component in both numerator and denominator.
These target-score errors do not measure
$\zeta_t=s_t-s_t^{\rm geo}$.

The independent Monte Carlo reference uses $10^5$ BAOAB
particles~\cite{leimkuhler2013rational}, initial Gaussian sampling seed
$73101$, and time step $0.002$. A BAOAB step consists of a half force kick, a
half position drift, the exact thermostat update
$v\leftarrow e^{-\gamma h}v+
\sqrt{(1-e^{-2\gamma h})/\beta}\,\xi$, $\xi\sim\mathcal N(0,1)$,
followed by the other half drift and half kick.

The sliced Wasserstein distance averages one-dimensional
Wasserstein-$1$ distances over $32$ fixed unit directions
obtained by normalizing independent Gaussian vectors
(seed $73106$).
PDE comparisons use $50000$ auxiliary samples from normalized positive
cell masses with uniform cell jitter. This leaves the signed PDE density
unchanged; sampling error contributes to these distances.

For the relative free energy, the normalization constant is
\begin{equation}\label{supp:eq:uld_energy}
 \begin{aligned}
 Z&=\sqrt{2\pi/\beta}\int_{\mathbb R}e^{-\beta U(x)}\,dx,\\
 \widehat{\mathcal E}(t)&=\frac1{N_{\rm eval}}\sum_j
  \left[l_t^{(j)}+\beta\left(U(x_t^{(j)})+
              \tfrac12(v_t^{(j)})^2\right)\right]+\log Z.
 \end{aligned}
\end{equation}
Adaptive quadrature evaluates the one-dimensional integral; the
analysis uses absolute tolerance $10^{-12}$. The log-density variables
start from the normalized Gaussian log density and satisfy
\[
 \dot l_t^{(j)}=-\nabla_z\cdot f_t(z_t^{(j)}).
\]
Damping does not enter this equation explicitly,
but affects the velocity field through the coupled parameter dynamics.
Equation~\eqref{supp:eq:uld_energy} estimates the continuous-flow energy,
with sampling and time-discretization errors, rather than the entropy of
the atomic measure. PDE energy uses quadrature over positive density cells
without mass renormalization.

\subsection{Reference checks and limitations of damping}
\label{supp:sec:uld_results}
The reference refinement studies are summarized in
Table~\ref{supp:tab:pde_checks}. Density differences are integrated on
the reference grid after spline interpolation. Writing $\rho$ and $s$
for the $512\times768$ reference density and score, the relative score
difference is
\[
 \left(\frac{\sum_{i\in\mathcal J}\rho(z_i)
                   |\widetilde s(z_i)-s(z_i)|^2}
                  {\sum_{i\in\mathcal J}\rho(z_i)|s(z_i)|^2}\right)^{1/2},
\]
where $\mathcal J$ contains reference grid points with $\rho(z_i)>10^{-8}$
at which the comparison score $\widetilde s$ is finite and passes its
density and interior acceptance criteria. These are refinement indicators rather
than rigorous errors relative to an exact solution. Across all recorded times and all four refinement
comparisons, the maximum relative score difference
is $7.39\times10^{-4}$, attained at $t=1$ on the
$128\times192$ grid. The reference has maximum mass
error $4.42\times10^{-14}$, negative mass $2.15\times10^{-14}$, and
two-cell boundary-strip mass $3.05\times10^{-12}$.

\begin{table}[tbp]
\centering
\begin{tabular}{rrlrr}
\hline
Grid & $h$ & Domain & Density $L^1$ difference & Score difference\\
\hline
$128\times192$ & $0.005$ & $[-4,4]\times[-6,6]$ & $4.580\times10^{-5}$ & $7.811\times10^{-5}$\\
$256\times384$ & $0.005$ & $[-4,4]\times[-6,6]$ & $1.219\times10^{-5}$ & $1.724\times10^{-5}$\\
$512\times768$ & $0.005$ & $[-4,4]\times[-6,6]$ & $5.494\times10^{-6}$ & $1.239\times10^{-5}$\\
$640\times896$ & $0.0025$ & $[-5,5]\times[-7,7]$ & $2.190\times10^{-11}$ & $1.390\times10^{-10}$\\
\hline
\end{tabular}
\caption{Kinetic-reference comparisons at $T=5$ against the
$512\times768$ solution with $h=0.0025$ on $[-4,4]\times[-6,6]$.
The score column is a relative full-score difference.}
\label{supp:tab:pde_checks}
\end{table}

Table~\ref{supp:tab:uld_damping} also includes $\eta_d=2$ switched on
at $t=2.5$ without a score reset. Let $\widehat s_t^{\rm geo}$ denote
undamped score transport along the generated parameter path, initialized
with the exact score. Then $E_{\rm geo}$ is defined by
\eqref{supp:eq:masked_error} with $Q=\widehat s_t^{\rm geo}$; it compares
with the target PDE score and does not measure $\zeta_t$.

The value $\eta_d=2$ was selected by prescribed-parameter
replay on $512$ representative evaluation particles over $[2.5,5]$.
Among $\{0.5,1,2\}$, it minimized the mean PDE-relative
score error. This calibration uses the reference PDE score and is
not a full coupled damping sweep.

\begin{table}[tbp]
\centering
\begin{tabular}{lrrrr}
\hline
$\eta_d(t)$ & $E_{\rm model}^x(T)$ & $E_{\rm carried}^x(T)$
 & $E_{\rm geo}(T)$ & $\mathrm{SW}_1$ to PDE\\
\hline
$0$ & $6.955\%$ & $27.960\%$ & $30.063\%$ & $0.00831$\\
$2\,\mathbf1_{[2.5,5]}$ & $2.485\%$ & $1.981\%$ & $30.255\%$ & $0.00832$\\
$2$ & $3.043\%$ & $2.676\%$ & $32.287\%$ & $0.00877$\\
\hline
\end{tabular}
\caption{Additional terminal diagnostics for the fixed-feature ULD
runs. The same masked evaluation convention is used for all score
columns; the superscript $x$ restricts to the position component.
Here $\mathrm{SW}_1$ is computed against samples from the reference
PDE solution, whereas Table~\ref{tab:uld_damped_score}
uses the BAOAB reference.}
\label{supp:tab:uld_damping}
\end{table}

\begin{figure}[tbp]
\centering
\includegraphics[width=\linewidth]{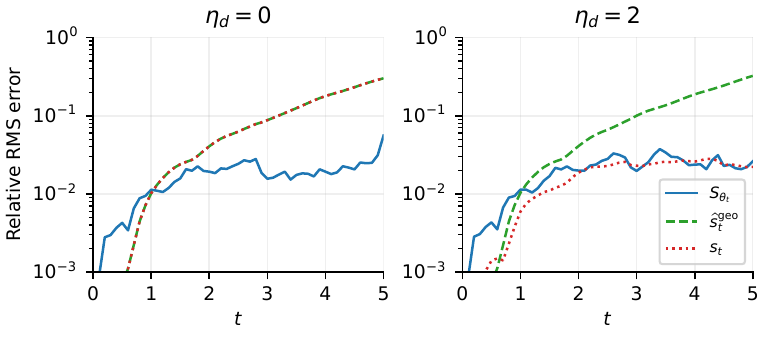}
\caption{Full-score errors against the reference PDE score on the
transported evaluation particles. The undamped geometric-score
diagnostic and the carried score coincide for $\eta_d=0$. Damping
improves the carried-score error without improving this geometric-score
diagnostic. The vertical range focuses on errors above $10^{-3}$.}
\label{supp:fig:uld_geo}
\end{figure}

Damping substantially improves the agreement between the carried and
target scores, while the geometric-score diagnostic remains large.
Indeed, with $q_t=\nabla_x\log(\rho_t/\rho_t^*)$ as in
Section~\ref{sec:parasnf_velocity_stability},
\[
 s_t-s_t^*(x_t)=\zeta_t+q_t(x_t),
\]
so a reduction in $E_{\rm carried}$ does not necessarily imply a
reduction in $\|\zeta_t\|_t$. The diagnostic $\widehat s_t^{\rm geo}$
is itself subject to time-discretization errors and may differ from
the exact score of the discrete pushforward.

\section{Evolving double-wing spiral distribution}
\label{supp:sec:spiral}

\subsection{Component densities, scores, and reference velocity}
\label{supp:sec:spiral_density}
The map in \eqref{eq:spiral_map} has an explicit inverse within
each wing. For $j\in\{-1,1\}$ and $x=(x_1,x_2,x_3)$, set
\begin{equation}\label{supp:eq:spiral_inverse}
 \begin{aligned}
 p&=jx_1-c(t),\quad q=x_3,\quad r^2=p^2+q^2,\\
 u&=p\cos\phi_t+q\sin\phi_t,\qquad
 v=-p\sin\phi_t+q\cos\phi_t,\\
 e&=jx_2-a_1(c(t)+p)-a_2q-a_3(r^2-\mu^2).
 \end{aligned}
\end{equation}
Here $\phi_t=\beta(t)+k(t)\log[(1+r^2)/(1+\mu^2)]$.
The radial twist preserves area, and the absolute determinant of the
three-dimensional sampling map is $\sigma(t)$. Consequently,
\begin{equation}\label{supp:eq:spiral_component}
 \rho_{j,t}(x)=\frac{\exp\!\left[-\frac12\left(
       \frac{(u-\mu)^2}{\tau^2}+\frac{v^2}{\delta^2}
                      +\frac{e^2}{\sigma(t)^2}\right)\right]}
                 {(2\pi)^{3/2}\tau\delta\sigma(t)}.
\end{equation}
The mixture is $\rho_t^*=(\rho_{+,t}+\rho_{-,t})/2$; its log density
is evaluated by log-sum-exp. With responsibilities
$\omega_j=\rho_{j,t}/\sum_i\rho_{i,t}$, its score is
$s_t^*=\sum_j\omega_j s_{j,t}$, where
\begin{equation}\label{supp:eq:spiral_score}
 s_{j,t}=-\frac{u-\mu}{\tau^2}\nabla_xu
         -\frac{v}{\delta^2}\nabla_xv
         -\frac{e}{\sigma(t)^2}\nabla_xe.
\end{equation}
All inverse-coordinate derivatives are evaluated analytically.

To give the velocity explicitly, put
$\dot\phi_t=\dot\beta(t)+\dot k(t)\log[(1+r^2)/(1+\mu^2)]$ and
$\Gamma_t=\dot\sigma(t)/\sigma(t)$. Differentiation at fixed latent
variables gives
\begin{equation}\label{supp:eq:spiral_velocity}
 v_{j,t}(x)=\begin{pmatrix}
  j(\dot c-\dot\phi_t q)\\
  j[a_1(\dot c-\dot\phi_t q)+a_2\dot\phi_t p+\Gamma_t e]\\
  \dot\phi_t p
 \end{pmatrix}.
\end{equation}
The common reference velocity is $f_t^*=\sum_j\omega_jv_{j,t}$.
The drift $b(t,x)=f_t^*(x)+2s_t^*(x)$ is prescribed independently of
the learned parameters, so the learned velocity is
$f_t=f_t^*+2(s_t^*-S_{\theta_t})$.

The implementation uses analytic, vectorized mixture
derivatives. In particular,
$\nabla_x\omega_j=\omega_j(s_{j,t}-s_t^*)$. For any model mixture,
writing $s=\sum_j\omega_j s_j$ and $H_j=\nabla_xs_j$ gives
\begin{equation}\label{supp:eq:mixture_hessian}
 H=\nabla_xs=\sum_j\omega_j
      [H_j+(s_j-s)(s_j-s)^\top].
\end{equation}
If $T_j=\operatorname{tr}H_j+|s_j|^2$, the higher derivative required
by score transport is evaluated through
\begin{equation}\label{supp:eq:mixture_graddiv}
 \nabla_x(\nabla_x\cdot s)
  =\sum_j\omega_j[(s_j-s)T_j+\nabla_xT_j]-2Hs.
\end{equation}
Analytic inverse-coordinate derivatives give $H_j$ and
$\nabla_xT_j$. The reference velocity derivatives follow from
\eqref{supp:eq:spiral_velocity} and the responsibility formula.

\subsection{Initialization, parameter dynamics, and paired trajectories}
\label{supp:sec:spiral_parameters}
The standard parametrization evolves $(\log c,k,\beta,\log\sigma)$
and fixes the six geometric constants to the values in
Section~\ref{subsec:spiral}. The expanded parametrization also evolves
$(\log\mu,\log\tau,\log\delta,a_1,a_2,a_3)$; these entries are not
frozen after initialization. Exponentiating the scale coordinates
enforces positivity.

We generate $N_{\rm fit}=65536$ fitting samples and $16384$ independent
validation samples, with seeds $125800$ and $125801$.
Twenty initial guesses combine
$k\in\{0,2,4,6,8\}$ and
$\beta\in\{-\pi,-\pi/2,0,\pi/2\}$; the remaining expanded scale
guesses use sample moments. We first perform maximum likelihood
estimation on the first $8192$ fitting samples using L-BFGS, with at
most $80$ iterations, history size $10$, and gradient/change tolerances
$10^{-7}/10^{-9}$. The two candidates with the smallest validation
implicit-score-matching losses are refined by $5000$ Adam iterations
with batch size $1024$ and learning rate $10^{-3}$.
For each candidate, the best validation iterate, checked every $500$
iterations, initializes full-sample L-BFGS refinement with at most $500$
iterations, history size $20$, and tolerances $10^{-8}/10^{-13}$.
Both L-BFGS stages use strong-Wolfe line search. We select the candidate
by its best validation loss and use its final full-sample training
optimum for evolution. All optimization stages use samples from the
initial distribution without access to the target score.
We initialize $s_0^{(j)}=S_{\theta_0}(x_0^{(j)})$, so that
$\delta_0=0$ while generally $\zeta_0\ne0$.

For the parametric mixture $q_\theta$, let $\rho_j$,
$s_j$, and $\omega_j$ denote its component densities,
component scores, and mixture responsibilities,
respectively. Define
$\chi_j=\nabla_\theta\log\rho_j$.
Using the equality of mixed derivatives, we obtain
\begin{equation}\label{supp:eq:mixture_parameter_jacobian}
 A_t(x)=\sum_j\omega_j\left[
       (\nabla_x\chi_j)^\top+(s_j-S_{\theta_t})\chi_j^\top\right].
\end{equation}
Here $\nabla_x\chi_j\in\mathbb R^{d_\theta\times3}$, so both terms
in brackets belong to $\mathbb R^{3\times d_\theta}$.
All parameter derivatives are taken with respect to the coordinates
specified in the corresponding parametrization. They are evaluated analytically.

To control the conditioning of the tangent projection, we solve
\[
 \dot\theta_t=\arg\min_{\xi\in\mathbb R^{d_\theta}}
 \left\{\|\mathsf A_t\xi+\mathsf h_t\|^2
                       +\lambda_t\|\xi\|^2\right\}.
\]
We choose the smallest $\lambda_t\geq0$ such that the condition number
of $\mathsf A_t^\top\mathsf A_t+\lambda_t I$ does not exceed
$\chi=10^6$. If $\sigma_1\geq\cdots\geq\sigma_{d_\theta}$ are the
singular values of the normalized score Jacobian $\mathsf A_t$, this gives
\begin{equation}\label{supp:eq:spiral_ridge}
 \lambda_t=\max\left\{0,
    \frac{\sigma_1^2-\chi\sigma_{d_\theta}^2}{\chi-1}\right\},
       \qquad \chi=10^6.
\end{equation}
Indeed, the condition-number constraint is
$(\sigma_1^2+\lambda_t)/(\sigma_{d_\theta}^2+\lambda_t)\leq\chi$.
The $3N_x\times d_\theta$ problem is solved by a thin SVD.
For $\lambda_t>0$, the SVD factors are
$\sigma_a/(\sigma_a^2+\lambda_t)$, applied to the negative projected
target. For $\lambda_t=0$, the inverse keeps only
$\sigma_a>10^{-12}\sigma_1$. A regularized tangent update generally
differs from an exact orthogonal projection.
In the expanded $\kappa=5$ experiment, ridge is active in $17591$ of
$40000$ Euler steps (maximum $\lambda_t=4.495$), with rank ten.
The standard Euler/RK2 runs below have rank four and zero ridge.

Trajectories use $8192$ common target-law initial samples with seed $726100$.
At time $t$, evaluation uses $32768$ independent target-law samples with
seed $736100+\operatorname{round}(10^6t)$.
DOP853~\cite{hairer1993solving} integrates $f_t^*$ with relative tolerance
$10^{-10}$ and absolute tolerance $10^{-12}$. Relaxing both tolerances
tenfold gives RMS difference $7.89\times10^{-10}$ in the expanded-feedback
experiment. Paired errors use all $N_x$ pairs sharing their initial conditions.

\subsection{Parameter recovery and an integrator comparison}
\label{supp:sec:spiral_results}
\begin{figure}[tbp]
\centering
\includegraphics[width=\linewidth]{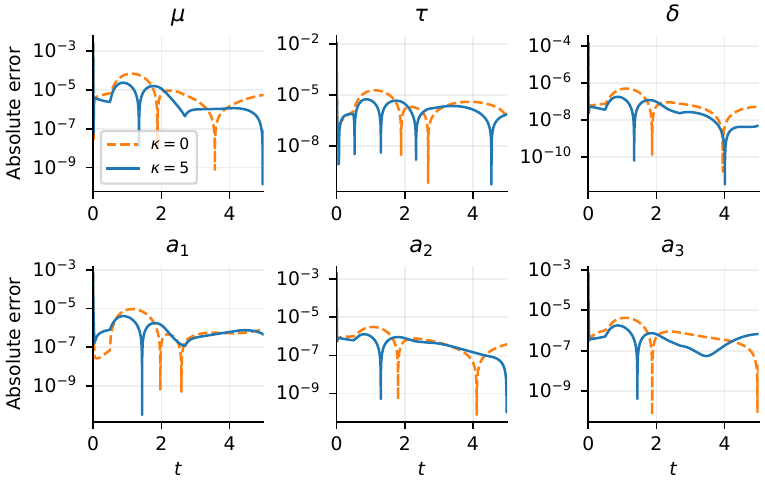}
\caption{Absolute errors of the six geometric constants in the expanded
parametrization, comparing the $\kappa=0$ and $\kappa=5$ Euler
runs from the same fitted initialization. All ten parameters evolve.
The curves use physical parameter values.}
\label{supp:fig:spiral_parameters}
\end{figure}

Table~\ref{supp:tab:spiral_parameters} lists the errors
in all ten physical parameters for the expanded
parametrization with $\kappa=5$.
Angular errors are computed modulo $2\pi$ using
principal differences. Figure~\ref{supp:fig:spiral_parameters} shows the six geometric
constants at spacing $0.000625$: rapid initial correction is followed by
smaller time-dependent errors. Feedback does not uniformly reduce every
parameter error.

\begin{table}[tbp]
\centering
\begin{tabular}{lrrr}
\hline
Parameter & Reference at $T=5$ & Initial signed error & Terminal signed error\\
\hline
$c$ & $2.512$ & $1.340\times10^{-4}$ & $8.618\times10^{-8}$\\
$k$ & $4.625$ & $-5.118\times10^{-4}$ & $7.665\times10^{-7}$\\
$\beta$ & $2.801$ & $1.111\times10^{-2}$ & $-6.132\times10^{-7}$\\
$\sigma$ & $0.1460$ & $-1.757\times10^{-3}$ & $1.076\times10^{-7}$\\
$\mu$ & $1.800$ & $2.581\times10^{-3}$ & $-7.239\times10^{-8}$\\
$\tau$ & $0.7200$ & $-1.085\times10^{-2}$ & $7.065\times10^{-7}$\\
$\delta$ & $0.2200$ & $1.404\times10^{-4}$ & $-4.988\times10^{-9}$\\
$a_1$ & $0.6500$ & $6.195\times10^{-4}$ & $4.528\times10^{-7}$\\
$a_2$ & $0.2200$ & $1.966\times10^{-3}$ & $-4.214\times10^{-9}$\\
$a_3$ & $0.2000$ & $6.359\times10^{-4}$ & $-6.764\times10^{-7}$\\
\hline
\end{tabular}
\caption{Expanded-parametrization recovery with $\kappa=5$. Signed
errors are computed in physical coordinates before rounding; the
reference column is displayed to four significant digits.}
\label{supp:tab:spiral_parameters}
\end{table}

Table~\ref{supp:tab:spiral_integrators} compares Euler and RK2 using
the standard parametrization with $\kappa=5$ and $40000$ tangent
projections. At the same projection budget, RK2 slightly improves
the trajectory accuracy, while the terminal score errors remain
comparable. The corresponding computational times are $4.43$ and
$5.01$ hours, respectively.

\begin{table}[tbp]
\centering
\begin{tabular}{lrrrr}
\hline
Method & $\Delta t$ & $E_{\rm model}^*(T)$ & $E_{\rm carried}(T)$ & $E_X(T)$\\
\hline
Euler & $0.000125$ & $1.083\times10^{-6}$ & $0.9066\%$ & $5.715\times10^{-4}$\\
RK2 & $0.00025$ & $1.064\times10^{-6}$ & $0.9116\%$ & $5.492\times10^{-4}$\\
\hline
\end{tabular}
\caption{Standard-parametrization comparison at $T=5$ with $\kappa=5$
and $40000$ tangent projections. Only the
carried-score column is expressed as a percentage.}
\label{supp:tab:spiral_integrators}
\end{table}

\FloatBarrier

\bibliographystyle{siamplain}
\bibliography{ref}
\end{document}